\documentclass[11pt,a4paper]{article}
\usepackage[T1]{fontenc}
\usepackage[utf8]{inputenc}
\usepackage[margin=29mm,top=26mm,bottom=26mm,headheight=14pt,headsep=21pt,footskip=30pt]{geometry}
\usepackage{amsmath,amssymb,amsthm,mathtools}
\usepackage{mathpazo}
\usepackage{microtype,enumitem,fancyhdr,xcolor}
\usepackage{titlesec}
\definecolor{navy}{RGB}{24,63,88}
\usepackage[colorlinks=true,linkcolor=navy,citecolor=navy,urlcolor=navy,
  bookmarksnumbered=true,pdfencoding=auto,psdextra,
  pdftitle={Nonlinear rigidity and variational limits of clamped hyperbolic shells},
  pdfauthor={Liang-Biao Chen and Peng-Fei Yao}]{hyperref}
\usepackage{bookmark}
\titlespacing*{\section}{0pt}{15pt plus 3pt minus 2pt}{9pt}
\titlespacing*{\subsection}{0pt}{13pt plus 2pt minus 2pt}{7pt}
\titlespacing*{\paragraph}{0pt}{9pt plus 2pt minus 2pt}{.65em}
\newtheorem{theorem}{Theorem}[section]
\newtheorem{proposition}{Proposition}[section]
\newtheorem{lemma}{Lemma}[section]
\theoremstyle{remark}
\newtheorem*{remark}{Remark}
\numberwithin{equation}{section}
\newcommand{\Aplus}{\ensuremath{\mathrm{A2}^{+}}}
\newcommand{\idmap}{\operatorname{id}}
\newcommand{\Rthree}{\mathbb R^3}
\newcommand{\dvol}{\,\mathrm d g}
\newcommand{\dtime}{\,\mathrm d t}
\newcommand{\SOthree}{\mathrm{SO}(3)}
\newcommand{\distop}{\operatorname{dist}}
\newcommand{\symop}{\operatorname{sym}}
\newcommand{\divop}{\operatorname{div}_g}
\newcommand{\trg}{\operatorname{tr}_g}
\newcommand{\Shspace}{\mathcal H^1_0(S_h;\Rthree)}

\newcommand{\strainQ}{\mathcal Q}
\newcommand{\energyW}{\mathbb W}
\newcommand{\tangent}{\mathrm{tan}}
\begin{document}
\setlength{\abovedisplayskip}{7.5pt plus 2pt minus 2pt}
\setlength{\belowdisplayskip}{7.5pt plus 2pt minus 2pt}
\setlength{\abovedisplayshortskip}{3pt plus 1pt}
\setlength{\belowdisplayshortskip}{5pt plus 1pt minus 1pt}
\thispagestyle{plain}
\begin{center}
{\Large\bfseries Nonlinear rigidity and variational limits\\[2pt]
of clamped hyperbolic shells\par}
\vspace{11pt}
{\large Liang-Biao Chen\quad and\quad Peng-Fei Yao\textsuperscript{*}\par}
\end{center}
\begingroup
\renewcommand{\thefootnote}{\fnsymbol{footnote}}
\footnotetext[1]{Supported by the National Natural Science Foundation of China (grant no. 12071463) and the Special Fund for Science and Technology Innovation Teams of Shanxi Province (grant no. 202204051002015).}
\endgroup
\begin{abstract}
On a negatively curved patch with a regular asymptotic chart on the closed square, we prove that a nonlinear rigidity estimate for boundary-fixing $H^1$ maps is equivalent to the existence of a uniformly positive $L^2$ equilibrium stress. The stretch error in $L^2$ controls the tangential displacement in $L^2$, the normal displacement in $H^{-1}$ and the linearized strain in $L^1$. A smooth example shows that positivity almost everywhere alone does not suffice. For shells of thickness $h$ clamped along their lateral boundary, the surface estimate yields the sharp factor $h^{-4/3}$ in the squared geometric rigidity inequality. At energy $h^\beta$ per unit thickness, the $\Gamma$-limit is a relaxed membrane energy for $0<\beta<2$ and a linear membrane energy for $\beta>8/3$. For $2\le\beta<8/3$, some partial conclusions are established and we realize positive semidefinite correctons diagonal in asymptotic coordinates for $C_c^2$ data. At $\beta=8/3$, the relaxed lower bound is attainable for a $C_c^2$ displacement if and only if its optimal correction vanishes.
\end{abstract}
\noindent{\small\textbf{Keywords.} Hyperbolic shells, geometric rigidity, $\Gamma$-convergence, membrane relaxation.\par}

\section{Introduction and main results}\label{sec:1}

Fixing the lateral boundary of a thin shell rules out rigid motions. How effectively does it suppress oscillations? On a surface of negative Gaussian curvature, the normal curvature vanishes in two directions at each point. In coordinates adapted to these directions, a tangential displacement can cancel the leading linear strain of a rapidly oscillating normal displacement. Even when the amplitude tends to zero, a term quadratic in the gradient can survive in the rescaled metric.

We first bound the gradient in terms of the elastic strain and the shell thickness $h$. A uniformly positive equilibrium stress turns a one-sided strain bound into an integral estimate. Integrating along the asymptotic curves from the clamped boundary then gives the displacement control needed for the sharp squared rigidity factor $h^{-4/3}$. We next ask when oscillations can lower the membrane energy. The rigidity bound forces their quadratic contribution to vanish at energies $o(h^{8/3})$ per unit thickness. At the critical scale, the same conclusion requires an additional argument for sequences attaining the relaxed lower bound.

\subsection{Rigidity of the midsurface}\label{sec:1.1}

Let $S$ be a bounded region of an oriented $C^2$ surface $M\subset\Rthree$ of negative Gaussian curvature $\kappa$. Write $g$ for the induced metric, $\mathbf n$ for the unit normal and $D$ for the Levi-Civita connection. With $\nabla$ the Euclidean connection, we take
$\Pi(X,Y)=\langle\nabla_X\mathbf n,Y\rangle$ for $X,Y\in T_pS$.
We use $g$ to identify vectors with covectors and symmetric bilinear forms with self-adjoint operators. Thus $g$ corresponds to the identity on $T_pS$. Set $\mathcal T=\operatorname{Sym}T^2S$ and write $\mathrm d g$ for the area element.

\medskip\noindent
\textbf{A1 (Asymptotic coordinates).}
There is a diffeomorphism $\alpha:J^2\to S$, $J=(0,1)$, such that $\partial_i=\alpha_{x_i}$ satisfy
\[
 \Pi(\partial_1,\partial_1)=\Pi(\partial_2,\partial_2)=0.
\]
The chart extends as a regular $C^2$ embedding to a neighborhood of $\overline J^{\,2}$, with curvature strictly negative on the closed patch. Thus the metric and its inverse are bounded, and $b=\Pi(\partial_1,\partial_2)$ is bounded away from zero. Denote the metric-dual frame by $X_1,X_2$, so $\langle X_i,\partial_j\rangle=\delta_{ij}$.

In the coordinate basis $(\partial_1,\partial_2)$ the normal displacement enters only the mixed component of the linearized strain. The global square in A1 also specifies how the asymptotic curves meet the boundary. Negative curvature alone gives no such boundary condition. For ruled patches, Proposition~\ref{proposition:D.1} gives an exact criterion, and Proposition~\ref{proposition:D.2} extends our results to strips with curved sides.

\medskip\noindent
\textbf{A2 (Equilibrium stress).}
There is a symmetric field $\mathcal P\in L^2(S;\mathcal T)$ with
\begin{equation}\label{eq:1.1}
 \mathcal P>0,\qquad \langle\mathcal P,\Pi\rangle=0,\qquad \divop\mathcal P=0\quad\text{on }S.
\end{equation}
The first two conditions hold almost everywhere, and divergence is distributional.

\medskip\noindent
\textbf{A2\textsuperscript{+} (Uniform positivity).}
For some $c_0>0$ there is a stress $\mathcal P$ as in \eqref{eq:1.1} with
\begin{equation}\label{eq:1.2}
 \mathcal P\ge c_0g \qquad\text{almost everywhere on }S.
\end{equation}
On a minimal surface one can take $\mathcal P=g$, since $\trg\Pi=0$. The negatively curved ruled patches of Appendix~\ref{sec:D} also admit a uniformly positive stress.

For $y\in H_0^1(S;\Rthree)$ write $y=W+w\mathbf n$, with $W$ tangent and $w=\langle y,\mathbf n\rangle$. Let $u=\idmap+y$ and write $u_*$ for its differential on $S$. The linearized strain $\Upsilon(y)=\symop DW+w\Pi$ enters the exact identity
\begin{equation}\label{eq:1.3}
 \tfrac12(u_*^\top u_*-g)=\Upsilon(y)+\tfrac12 y_*^\top y_*.
\end{equation}
\begin{theorem}[Nonlinear rigidity of the midsurface]\label{theorem:1.1}
Assume A1 and \Aplus. There is a constant $C>0$ such that every $y=W+w\mathbf n\in H^1_0(S;\Rthree)$ satisfies
\begin{equation}\label{eq:1.4}
 \|W\|_{L^2(S)}+\|w\|_{H^{-1}(S)}+\|\Upsilon(y)\|_{L^1(S)}
 \le C\big\|(u_*^\top u_*)^{1/2}-g\big\|_{L^2(S)},
\end{equation}
where $H^{-1}(S)=[H^1_0(S)]^*$.
\end{theorem}

To see where uniform positivity enters, put $e=|(u_*^\top u_*)^{1/2}-g|$ and $\delta(u)=\|e\|_2$. The pointwise estimate \eqref{eq:2.2} gives $B=eg-\Upsilon(y)\ge0$. Integration by parts eliminates $DW$ because $\divop\mathcal P=0$ and $W$ has zero trace. Orthogonality to $\Pi$ eliminates $w\Pi$. Hence
\[
 c_0\int_S\trg B\dvol\le\int_S\langle\mathcal P,B\rangle\dvol
 =\int_S e\,\trg\mathcal P\dvol\le C\delta(u).
\]
This bounds $\Upsilon(y)$ in $L^1$. Integrating the diagonal equations from both ends of the coordinate lines controls $W$ in $L^2$. Directions of opposite normal curvature give the $H^{-1}$ bound on $w$.

Under A1, even the strain term in \eqref{eq:1.4} implies the existence of a stress satisfying \Aplus\ (Theorem~\ref{theorem:B.1}). Proposition~\ref{proposition:C.1} gives a smooth patch satisfying A2 on which \eqref{eq:1.4} fails. Taking the trace in \eqref{eq:1.3} and using \eqref{eq:1.4}, Poincar\'e's inequality and $\|u_*^\top u_*-g\|_1\le C(\delta(u)+\delta(u)^2)$, we obtain
\begin{equation}\label{eq:1.5}
 \|u-\idmap\|_{H^1(S)}^2\le C\bigl(\delta(u)+\delta(u)^2\bigr).
\end{equation}
Thus vanishing stretch error implies strong $H^1$ convergence to the inclusion.

For the uniqueness of a short map, A2 alone suffices. If $u_*^\top u_*\le g$ and $u$ has trace $\idmap$, then $u_*$ is bounded. Pairing \eqref{eq:1.3} with $\mathcal P$ gives
\[
 0\ge\int_S\langle\mathcal P,u_*^\top u_*-g\rangle\dvol
 =\int_S\langle\mathcal P,y_*^\top y_*\rangle\dvol\ge0 .
\]
Positivity almost everywhere forces $y_*=0$, hence $y=0$. This excludes a nontrivial strictly short starting immersion with these boundary data for Nash--Kuiper approximation \cite{Kuiper,Nash}. On the round sphere, by contrast, Hungerb\"uhler and Wasem \cite[Corollary~1]{HW} constructed infinitely many $C^1$ isometric embeddings agreeing with the inclusion on the equator.

\subsection{The sharp thickness exponent}\label{sec:1.2}

For sufficiently small $h>0$, define the shell and its lateral boundary by
\[
 S_h=\{p+s\mathbf n(p):p\in S,\ |s|<h/2\},\qquad
 (\partial S)_h=\{p+s\mathbf n(p):p\in\partial S,\ |s|<h/2\}.
\]
Geometric rigidity on thin domains \cite{FJM,FJM2,LMP} gives, for each $u\in H^1(S_h;\Rthree)$, a single rotation $R\in\SOthree$ such that
\begin{equation}\label{eq:1.6}
 \|\nabla u-R\|_{L^2(S_h)}^2\le Ch^{-2}\|\distop(\nabla u,\SOthree)\|_{L^2(S_h)}^2.
\end{equation}
We now require $u=\idmap+y$ to agree with the identity on the lateral boundary and leave both faces free. Set
\[
 \Shspace=\{y\in H^1(S_h;\Rthree):y=0\text{ on }(\partial S)_h\}.
\]
Let $\mu(S)$ be the infimum of the exponents $\gamma$ for which
\begin{equation}\label{eq:1.7}
 \|\nabla y\|_{L^2(S_h)}^2\le Ch^{-\gamma}
       \|\distop(I+\nabla y,\SOthree)\|_{L^2(S_h)}^2
\end{equation}
holds for every $y\in\Shspace$, uniformly for small $h$.

\paragraph{Linear and nonlinear estimates.}
Linearizing \eqref{eq:1.7} at the identity replaces the distance on the right by $|\symop\nabla y|$. For negatively curved shells in principal coordinates, Harutyunyan \cite{Har} proved the sharp squared Korn factor $h^{-4/3}$ with zero tangential components on one pair of edges and periodic tangential components on the other. Yao \cite{YaoKorn} obtained the same linear exponent on noncharacteristic regions without requiring one global principal chart. Linearization cannot be reversed directly, since the distance in \eqref{eq:1.7} vanishes at every rotation, however far it is from $I$.

For the nonlinear inequality with a freely chosen rotation as in \eqref{eq:1.6}, Yao \cite[Theorem~1.1]{YaoLower} proved a lower bound of $4/3$ on the exponent for hyperbolic shells. For the clamped problem, Chen and Yao \cite[Theorem~1.2]{CY} obtained \eqref{eq:1.7} with $\gamma=11/6+\theta$ for every sufficiently small $\theta>0$ on negatively curved minimal and ruled patches satisfying their hypotheses, including compact containment in a noncharacteristic region. This gives $\mu(S)\le11/6$ there. Under A1 and \Aplus\ we obtain the following bound at the sharp exponent.

\begin{theorem}[Sharp geometric rigidity for clamped shells]\label{theorem:1.2}
Assume A1 and \Aplus. There exist $C,h_0>0$ such that, for every $0<h<h_0$ and every $y\in\Shspace$,
\begin{equation}\label{eq:1.8}
 \|\nabla y\|_{L^2(S_h)}^2\le Ch^{-4/3}
       \|\distop(I+\nabla y,\SOthree)\|_{L^2(S_h)}^2.
\end{equation}
The exponent is optimal, so $\mu(S)=4/3$.
\end{theorem}

The lateral trace enters twice. First, it lets us apply Theorem~\ref{theorem:1.1} on each slice. In the notation of \eqref{eq:3.1}, let $X$ and $d$ be the $L^2$ norms of the displacement gradient and the distance to rotations on the fixed domain, and set $b_h=d+hX$. Duality between $H^{-1}$ and $H^1_0$ bounds the $L^2$ norm of the average displacement by $C(b_hX)^{1/2}$. Second, the trace permits integration by parts against a matrix field assembled from local rotations on patches of diameter comparable to $h$. Differentiating the partition of unity costs $h^{-1}$. These estimates give
\[
 X^2\le C\bigl(h^{-1}b_h^{3/2}X^{1/2}+Xb_h+b_h^2\bigr).
\]
Young's inequality gives $X\le Ch^{-2/3}b_h$. Absorbing $Ch^{1/3}X$ yields \eqref{eq:1.8}.

For optimality, a tangential oscillation cancels the leading curvature term of a normal wave of wavelength $\ell$. The remaining surface strain is $O(\ell^2)$, and extension through the thickness costs $O(h/\ell)$. Balancing these errors gives $\ell=h^{1/3}$ and strain of order at most $h^{2/3}$ for a gradient of order one. Linearizing \eqref{eq:1.7} on this compactly supported surface test forces $\gamma\ge4/3$ even with the lateral clamp.

\subsection{Three-dimensional energy and the critical scale}\label{sec:1.3}

In the absence of external loads, the energy per unit thickness is
\begin{equation}\label{eq:1.9}
 E_h(y)=\frac1h\int_{S_h}\energyW(I+\nabla y)\,\mathrm dz,\qquad y\in\Shspace .
\end{equation}
The stored energy density $\energyW:\mathbb R^{3\times3}\to[0,\infty]$ satisfies
\begin{enumerate}[label=(W\arabic*),leftmargin=3.2em,itemsep=2pt,topsep=4pt,parsep=0pt]
 \item $\energyW$ is Borel measurable and $C^2$ in a neighborhood of $\SOthree$.
 \item $\energyW(RF)=\energyW(F)$ for $R\in\SOthree$, $F\in\mathbb R^{3\times3}$, and $\energyW(I)=0$.
 \item For some $c>0$, $\energyW(F)\ge c\,\distop^2(F,\SOthree)$ for all $F\in\mathbb R^{3\times3}$.
\end{enumerate}
For $\beta>0$ we study $h^{-\beta}E_h$. Equip $\Omega=S\times I_0$, $I_0=(-1/2,1/2)$, with the product metric $g+\mathrm dt^2$. The map $\pi_h(p,t)=p+ht\mathbf n(p)$ satisfies
\begin{equation}\label{eq:1.10}
 (\pi_h)_*X=(g+ht\Pi)X,\qquad (\pi_h)_*\partial_t=h\mathbf n(p),\qquad X\in T_pS .
\end{equation}
With $H=\tfrac12\trg\Pi$, we have for $f\in L^1(S_h)$
\begin{equation}\label{eq:1.11}
 \frac1h\int_{S_h} f\,\mathrm dz
   =\int_\Omega(f\circ\pi_h)J_h\dvol\dtime,\qquad
 J_h=1+2htH+h^2t^2\kappa .
\end{equation}
Thus $E_h(y_h)=\int_\Omega\energyW(F_h)J_h\dvol\dtime$, where $F_h=(I+\nabla y_h)\circ\pi_h$ and $J_h=1+O(h)$ uniformly.

\paragraph{From rigidity to the quadratic correction.}
Suppose $E_h(y_h)\le Ch^\beta$ and put $a_h=h^{\beta/2}$. By (W3), $\|\distop(F_h,\SOthree)\|_{L^2(\Omega)}=O(a_h)$. Applying \eqref{eq:1.8} and dividing the squared bound by the strain scale $a_h$ gives
\begin{equation}\label{eq:1.12}
 \frac1{a_h}\int_\Omega |F_h-I|^2\dvol\dtime
 \le C a_h h^{-4/3}=C h^{\beta/2-4/3}.
\end{equation}
This bound forces the quadratic term to vanish for $\beta>8/3$. At $\beta=8/3$ it is merely bounded. To see what can persist, let $Y_h=y_h\circ\pi_h$. The stretch error of each slice is bounded by $\distop(F_h,\SOthree)+Ch|F_h-I|$, hence is $O(a_h)$ in $L^2(\Omega)$. Applying \eqref{eq:1.5} slice by slice and using \eqref{eq:1.10}--\eqref{eq:1.12} gives
\[
 M_h=\frac1{2a_h}\int_{I_0}(\nabla_S Y_h)^\top\nabla_S Y_h\dtime\ge0,\qquad
 \|M_h\|_{L^1(S)}\le C\min\{1,h^{\beta/2-4/3}\}.
\]
Along a subsequence $M_h\,\mathrm d g$ converges weakly-* to a positive semidefinite measure $\mu$. Expanding the stretch and averaging through the thickness gives $B\,\mathrm d g=\Upsilon(\eta)+\mu$ in \eqref{eq:4.6}, where $B$ is the limiting tangential stretch strain and $\eta$ the limiting rescaled displacement. This sign allows wrinkles to offset compression.

\paragraph{Related limits.}
For clamped flat membranes, Conti, Maggi and M\"uller \cite{CMM} derived a relaxed F\"oppl theory for $0<\beta<4$. For shells at energy scale $h^4$, Lewicka, Mora and Pakzad \cite[Theorems~2.1--2.2]{LMP} normalized by rigid motions and used infinitesimal isometries and finite strains. For $2<\beta<4$, Yao \cite{YaoMatch} obtained bending recovery by matching infinitesimal isometries on sufficiently regular noncharacteristic hyperbolic patches. Here the lateral trace fixes the reference configuration. Both components of the average displacement are divided by $a_h$. In the relaxed regime, a recovery sequence must generate the optimal correction to the membrane strain.

\subsection{Admissible displacements and candidate energies}\label{sec:1.4}

Set $\strainQ_3(F)=D^2\energyW(I)[F,F]$. For $A\in\mathcal T_p$ define
\begin{equation}\label{eq:1.13}
 \strainQ_2(p,A)=\min\{\strainQ_3(F): F\in\mathbb R^{3\times3},\
       (\symop F)_{\tangent}=A\},
\end{equation}
where $F_{\tangent}(X,Y)=\langle X,FY\rangle$ for $X,Y\in T_pS$. We often omit $p$. Frame indifference and coercivity make $\strainQ_2$ positive definite on symmetric tangential tensors.

The displacement space suggested by \eqref{eq:1.4} is
\[
 \mathcal V(S;\Rthree)=L^2(S;TS)\oplus H^{-1}(S),\qquad
 \|\eta\|_{\mathcal V}^2=\|W\|_{L^2(S)}^2+\|w\|_{H^{-1}(S)}^2.
\]
Write $\eta=W+w\mathbf n$ and interpret $\Upsilon(\eta)=\symop DW+w\Pi$ distributionally. By Section~\ref{sec:2}, A1 implies $\Pi\in W^{1,\infty}$. Thus contraction with $\Pi$ maps $H^1_0(S;\mathcal T)$ continuously into $H^1_0(S)$, and $\Upsilon:\mathcal V\to H^{-1}(S;\mathcal T)$ is bounded.

\paragraph{The linear regime.}
Write $W=w_1X_1+w_2X_2$ and identify scalar fields with their pullbacks to $J^2$. Let
\[
 \mathcal V_0=\{\eta\in\mathcal V:w_i\in L^2(J_{x_{3-i}};H^1_0(J_{x_i})),\ i=1,2\}.
\]
For almost every value of the other coordinate, $w_i$ has a square-integrable derivative in $x_i$ and zero trace at both endpoints. We use the norm
\[
 \|\eta\|_{\mathcal V_0}^2
 =\sum_{i=1}^2\bigl(\|w_i\|_{L^2(J^2)}^2+\|\partial_{x_i}w_i\|_{L^2(J^2)}^2\bigr)
  +\|w\|_{H^{-1}(S)}^2 .
\]
These directional traces reflect the identity $\Upsilon(\eta)(\partial_i,\partial_i)=\partial_{x_i}w_i-\langle W,D_{\partial_i}\partial_i\rangle$ from A1. For $\beta>8/3$ set
\begin{equation}\label{eq:1.14}
 I_\beta(\eta)=\frac12\int_S\strainQ_2\bigl(\Upsilon(\eta)\bigr)\dvol
 \quad\text{if }\eta\in\mathcal V_0\text{ and }\Upsilon(\eta)\in L^2(S;\mathcal T).
\end{equation}
Set $I_\beta=+\infty$ elsewhere in $\mathcal V$.

\paragraph{The relaxed functional.}
For $0<\beta\le8/3$, $\Upsilon(\eta)$ may be a measure. We express the boundary condition by testing against tensile stresses. For smooth $T$ use
\begin{equation}\label{eq:1.15}
 \langle\divop T,X\rangle=\divop(\iota_X T)-\langle T,DX\rangle,\qquad
 \langle\iota_XT,Y\rangle=T(X,Y),
\end{equation}
where $DX(Y,Z)=\langle D_Z X,Y\rangle$. Extend divergence by duality and set
\begin{equation}\label{eq:1.16}
\begin{aligned}
 \mathcal D&=\{T\in L^2(S;\mathcal T): \divop T\in L^2(S;TS),\ \langle\Pi,T\rangle\in H^1_0(S)\},\\
 \mathcal K&=\{T\in\mathcal D:T\ge0\text{ a.e.}\}.
\end{aligned}
\end{equation}
The work of $T\in\mathcal D$ on $\eta=(W,w)$ is
\begin{equation}\label{eq:1.17}
 L_\eta(T)=-\int_S\langle W,\divop T\rangle\dvol+
 \langle w,\langle\Pi,T\rangle\rangle_{H^{-1},H^1_0}.
\end{equation}
For smooth $\eta$ of zero trace this equals $\int_S\langle\Upsilon(\eta),T\rangle\dvol$. A test stress may exert nonzero boundary traction, so \eqref{eq:1.17} detects boundary work even when $\eta$ lacks a classical trace.

Denote the finite symmetric tensor-valued Radon measures on $S$ by $\mathcal M(S;\mathcal T)$ and the positive semidefinite ones by $\mathcal M_+(S;\mathcal T)$. Let $\mathcal{BV}$ consist of $\eta\in\mathcal V$ with $\Upsilon(\eta)\in\mathcal M(S;\mathcal T)$ and
\begin{equation}\label{eq:1.18}
 m(\eta):=\sup\{L_\eta(T): T\in\mathcal K,\ \|T\|_{L^2(S)}\le1\}<\infty .
\end{equation}
Appendix~\ref{sec:A} identifies $m(\eta)$ with the least $L^2$ norm of a field $A$ satisfying
$\int_S\langle A,T\rangle\dvol\ge L_\eta(T)$ for all $T\in\mathcal K$. Define
\[
 \mathcal Y=\{\eta\in\mathcal{BV}:\Upsilon(\eta)+\mu=A\,\mathrm dg
 \text{ for some }\mu\in\mathcal M_+(S;\mathcal T),\ A\in L^2(S;\mathcal T)\}.
\]
For $0<\beta\le8/3$ and $\eta\in\mathcal Y$ let
\begin{equation}\label{eq:1.19}
 I_\beta(\eta)=\frac12
 \min_{\substack{\mu\in\mathcal M_+(S;\mathcal T),\ A\in L^2(S;\mathcal T)\\
             \Upsilon(\eta)+\mu=A\,\mathrm dg}}
 \int_S\strainQ_2(A)\dvol .
\end{equation}
Set $I_\beta=+\infty$ outside $\mathcal Y$. The constraint is an equality of measures. Only the $L^2$ density of the total strain enters the energy. The admissible densities form a closed convex subset of $L^2$. Coercivity and strict convexity yield a unique minimizer $A_0$ and hence a unique optimal correction $\mu_0=A_0\,\mathrm dg-\Upsilon(\eta)$.

\subsection{Compactness, lower bounds, and recovery}\label{sec:1.5}

We use sequential $\Gamma$-convergence for weak convergence in $\mathcal V$ of the rescaled thickness averages. The lower bound holds at every $\beta>0$. The range of recovery depends on which corrections can be generated by clamped deformations.

\begin{theorem}[Variational limits]\label{theorem:1.3}
Assume A1, \Aplus\ and (W1)--(W3), with the spaces and functionals of Section~\ref{sec:1.4}. Fix $\beta>0$. Let $y_h\in\Shspace$ satisfy
\begin{equation}\label{eq:1.20}
 E_h(y_h)=\frac1h\int_{S_h}\energyW(I+\nabla y_h)\,\mathrm dz\le Ch^\beta.
\end{equation}
Define
\begin{align}
 \eta_h(p,t)&=h^{-\beta/2}y_h\circ\pi_h(p,t)=W_h(p,t)+w_h(p,t)\mathbf n(p),\label{eq:1.21}\\
 \widehat\eta_h(p)&=\int_{I_0}\eta_h(p,t)\dtime=\widehat W_h(p)+\widehat w_h(p)\mathbf n(p).\label{eq:1.22}
\end{align}
\textup{\textbf{(i) Compactness.}} Along a subsequence there exists $\eta=W+w\mathbf n\in\mathcal V$ such that
\[
\begin{alignedat}{2}
 \widehat W_h&\rightharpoonup W&&\quad\text{in }L^2(S;TS),\\
 \widehat w_h&\rightharpoonup w&&\quad\text{in }H^{-1}(S),\\
 \Upsilon(\widehat\eta_h)&\rightharpoonup\Upsilon(\eta)&&\quad\text{in }H^{-1}(S;\mathcal T),\\
 \Upsilon(\widehat\eta_h)&\stackrel{*}{\rightharpoonup}\Upsilon(\eta)&&\quad\text{in }\mathcal M(S;\mathcal T).
\end{alignedat}
\]
For $0<\beta\le8/3$ we have $\eta\in\mathcal Y$. For $\beta>8/3$ we have $\eta\in\mathcal V_0$ and $\Upsilon(\eta)\in L^2(S;\mathcal T)$. More precisely, in the latter case, with
\[
 B_h=\frac1{a_h}\int_{I_0}\bigl[(F_h^\top F_h)^{1/2}-I\bigr]_{\tangent}\dtime ,
\]
we have
\begin{equation}\label{eq:1.23}
 B_h\rightharpoonup\Upsilon(\eta)\quad\text{in }L^2(S;\mathcal T),\qquad
 \|\Upsilon(\widehat\eta_h)-B_h\|_{L^1(S)}\longrightarrow0.
\end{equation}
\textup{\textbf{(ii) Lower bound.}} For every sequence $y_h\in\Shspace$ with $\widehat\eta_h\rightharpoonup\eta$ in $\mathcal V$,
\[
 \liminf_{h\to0^+}h^{-\beta} E_h(y_h)\ge I_\beta(\eta).
\]
\textup{\textbf{(iii) Recovery.}} Let $\beta\in(0,2)\cup(8/3,\infty)$. For every $\eta\in\mathcal V$ with $I_\beta(\eta)<\infty$ there exist $y_h\in\Shspace$ satisfying the convergences in (i) and
\begin{equation}\label{eq:1.24}
 \lim_{h\to0^+}h^{-\beta}E_h(y_h)=I_\beta(\eta).
\end{equation}
\end{theorem}

Thus \eqref{eq:1.19} is the $\Gamma$-limit for $0<\beta<2$, and \eqref{eq:1.14} is the $\Gamma$-limit for $\beta>8/3$. In the latter range \eqref{eq:1.23} gives weak $L^1$ convergence of the averaged linearized strains to an $L^2$ limit, without asserting an $L^2$ bound on those strains. At targets of infinite energy the upper inequality is automatic. One may approximate the target in $\mathcal V$ by compactly supported smooth fields in the chart, multiply by $a_h$ and extend constantly through the thickness.

\subsection{Attainable corrections and the critical case}\label{sec:1.6}

Retain the geometric and material hypotheses of Theorem~\ref{theorem:1.3}. For $0<\beta<2$ the construction of Section~\ref{sec:5.3} realizes finite sums of positive rank-one fields at separated wavelengths
\[
 h^{1-\beta/4}\ll\delta_N\ll\cdots\ll\delta_1\ll h^{\beta/4},
 \qquad r_h\ll s_h\ \text{meaning } r_h/s_h\to0 .
\]
The left constraint controls variation across the thickness. The right makes the curvature term negligible. Theorem~\ref{theorem:A.1} approximates the total strain by sums of strains of $C_c^2$ displacements and positive semidefinite fields. Decomposing the latter locally into rank-one terms gives recovery for every finite-energy displacement. The wavelength interval closes at $\beta=2$. Along asymptotic coordinates a tangential correction cancels the leading curvature term, so it suffices that $\delta_1^2\ll h^{\beta/4}$. For two such waves the conditions become
\[
 h^{1-\beta/4}\ll\delta_2\ll\delta_1\ll h^{\beta/8},
\]
which are compatible precisely for $\beta<8/3$.

\begin{proposition}[Corrections in asymptotic coordinates]\label{proposition:1.1}
Let $2\le\beta<8/3$, $\eta=W+w\mathbf n\in C_c^2(S;\Rthree)$ and
\[
 \mu=m_1 X_1\otimes X_1+m_2 X_2\otimes X_2,\qquad
 m_i\in C_c^2(S),\quad m_i\ge0\quad(i=1,2).
\]
There exist $y_h\in\Shspace$ satisfying the convergences in Theorem~\ref{theorem:1.3}(i) and
\begin{equation}\label{eq:1.25}
 \lim_{h\to0^+}h^{-\beta}E_h(y_h)
   =\frac12\int_S\strainQ_2\bigl(\Upsilon(\eta)+\mu\bigr)\dvol .
\end{equation}
\end{proposition}

This gives recovery for \eqref{eq:1.19} when its minimizer satisfies $\mu_0=\mu\,\mathrm dg$ with $\mu$ as above. General positive semidefinite corrections remain outside this construction.

\begin{proposition}[Attainment at the critical scale]\label{proposition:1.2}
Let $\beta=8/3$ and $\eta=W+w\mathbf n\in C_c^2(S;\Rthree)$. Let $\mu_0$ be the minimizing measure in \eqref{eq:1.19}. There exists a sequence $y_h\in\Shspace$ satisfying the convergences in Theorem~\ref{theorem:1.3}(i) and
\begin{equation}\label{eq:1.26}
 \lim_{h\to0^+} h^{-8/3}E_h(y_h)=I_{8/3}(\eta)
\end{equation}
if and only if $\mu_0=0$.
\end{proposition}

When $\mu_0=0$, the extension of $a_h\eta$ in Lemma~\ref{lemma:5.1} suffices. Conversely, the collapse of the wavelength interval only rules out the preceding construction. To prove necessity for arbitrary sequences, we use more than \eqref{eq:1.12}. Equality in the lower bound forces strong convergence of the rescaled strains in the rotating frame to a field independent of thickness (Lemma~\ref{lemma:4.1}). On each patch $Q$ we subtract the affine map $z\mapsto a_hG_Qz$ from the deformation, where $G_Q$ is the patch average of this limit field. Local rigidity then gives the improved estimate \eqref{eq:6.6}. Integration by parts then gives $M_h\to0$ in $L^1$.

For an example, take $p_0\in S$ and $\chi\in C_c^2(S)$ equal to one on a neighborhood $U$ of $p_0$. The displacement $\eta(p)=-\chi(p)(p-p_0)$ has $\Upsilon(\eta)=-g$ on $U$. The correction $\mathbf{1}_U\,g\,\mathrm dg$ cancels this strain on $U$ and strictly lowers the energy relative to zero correction. Hence $\mu_0\ne0$. Proposition~\ref{proposition:1.2} rules out \eqref{eq:1.19} as the critical $\Gamma$-limit. The full critical functional remains to be determined.

Sections~\ref{sec:2} and~\ref{sec:3} prove the rigidity estimates. Section~\ref{sec:4} establishes compactness and the lower bound. Sections~\ref{sec:5} and~\ref{sec:6} treat recovery and critical equality. Appendix~\ref{sec:A} proves the density theorem, Appendices~\ref{sec:B} and~\ref{sec:C} examine the stress hypothesis, and Appendix~\ref{sec:D} treats ruled patches.

\clearpage

\section{Nonlinear rigidity of the midsurface}\label{sec:2}

\paragraph{Regularity in asymptotic coordinates.}
Although the chart is only assumed to be $C^2$, its normal has two continuous coordinate derivatives.
Indeed, for $b=\Pi(\partial_1,\partial_2)$ the asymptotic identities give
$\partial_{x_1}\mathbf n=bX_2$ and $\partial_{x_2}\mathbf n=bX_1$.
Commuting the distributional derivatives of $\mathbf n$ yields
\begin{equation}\label{eq:2.1}
  X_2\,\partial_{x_2}b-X_1\,\partial_{x_1}b
     = b\bigl(\partial_{x_1}X_1-\partial_{x_2}X_2\bigr).
\end{equation}
Here the $X_i$ are $C^1$ and $b$ is continuous. The product rule is valid by testing first derivatives of continuous functions against $C_c^1$ functions. Pairing \eqref{eq:2.1} with $\partial_1$ and $\partial_2$ separately shows that both weak first derivatives of $b$ are continuous up to the boundary. Thus $b$ is $C^1$, the normal is $C^2$ in the chart, and $\Pi$ is $C^1$. We measure regularity of tangent fields and tensors by their ambient components in this chart, extending tensors by zero on the normal.

\paragraph{A one-sided estimate.}
Write $U=(u_*^\top u_*)^{1/2}$, $e=|U-g|$ and $\delta=\|e\|_2$. All tensor norms are induced by the metric. The starting point is a one-sided estimate that holds for every $H^1$ displacement. For a unit tangent vector $\tau$,
\[
 \Upsilon(y)(\tau,\tau)=\langle u_*\tau,\tau\rangle-1
    \le |u_*\tau|-1=|U\tau|-1\le e.
\]
Consequently,
\begin{equation}\label{eq:2.2}
 \Upsilon(y)\le eg\qquad\text{almost everywhere on }S.
\end{equation}

\begin{proof}[Proof of Theorem~\ref{theorem:1.1}]
\emph{Step 1. Control of the linearized strain.}
Let $\mathcal P$ satisfy \eqref{eq:1.2}. The tensor $B=eg-\Upsilon(y)$ is positive semidefinite and belongs to $L^2$. Since $W$ has zero trace, the equilibrium equations give
\[
 \int_S\langle\mathcal P,\Upsilon(y)\rangle\,\mathrm{d}g
 =\int_S\langle\mathcal P,DW\rangle\,\mathrm{d}g
   +\int_S w\langle\mathcal P,\Pi\rangle\,\mathrm{d}g=0.
\]
The first integral on the right vanishes by density in $H_0^1$. Thus
\[
 c_0\int_S |B|\,\mathrm{d}g
 \le c_0\int_S \operatorname{tr}_g B\,\mathrm{d}g
 \le \int_S\langle\mathcal P,B\rangle\,\mathrm{d}g
 =\int_S e\,\operatorname{tr}_g\mathcal P\,\mathrm{d}g\le C\delta.
\]
In particular,
\begin{equation}\label{eq:2.3}
 \|\Upsilon(y)\|_{L^1(S)}\le C\delta.
\end{equation}
This calculation pairs two $L^2$ tensors. It requires no upper pointwise bound on the stress.

\emph{Step 2. Tangential components.}
Put $W_i=\langle W,\partial_i\rangle$ and $E_{ii}=\Upsilon(y)(\partial_i,\partial_i)$. By A1,
\begin{equation}\label{eq:2.4}
 \partial_{x_i}W_i=E_{ii}+\sum_{k=1}^2\Gamma^k_{ii}W_k\qquad(i=1,2).
\end{equation}
Coordinate and intrinsic norms are uniformly equivalent. On almost every coordinate line the component $W_i$ vanishes at both endpoints. First integrate from the left endpoint. With $\omega(x)=\exp[-\lambda(x_1+x_2)]$ and $E=\Upsilon(y)$, Fubini's theorem gives
\[
 \int_{J^2}\omega|W_i|\,\mathrm{d}x
 \le \frac C\lambda\int_{J^2}\omega(|E|+|W_1|+|W_2|)\,\mathrm{d}x.
\]
Indeed, at fixed $x_j$ with $j=3-i$, the integral of the weight over $s<x_i<1$ is at most $e^{-\lambda(s+x_j)}/\lambda$. Sum over $i$ and choose a fixed large $\lambda$. Absorbing the two component terms and removing the weight yields
\begin{equation}\label{eq:2.5}
 \|W\|_1\le C\|\Upsilon(y)\|_1\le C\delta.
\end{equation}

To improve the integrability, set $j=3-i$ and let $\rho_i(x)=\exp(-\int_0^{x_i}\Gamma^i_{ii}\,\mathrm{d}s)$, where the integral is along the $i$th coordinate line. Both $\rho_i$ and $\rho_i^{-1}$ are bounded. Equations \eqref{eq:2.2} and \eqref{eq:2.4} imply
\[
 \partial_{x_i}(\rho_iW_i)=\rho_i(E_{ii}+\Gamma^j_{ii}W_j)\le C(e+|W_j|).
\]
Integration from the left bounds $W_i$ from above, and integration to the right bounds $-W_i$ from above. In particular,
\[
 |W_1(x)|\le C\int_0^1(e+|W_2|)(s,x_2)\,\mathrm{d}s,\qquad
 |W_2(x)|\le C\int_0^1(e+|W_1|)(x_1,s)\,\mathrm{d}s.
\]
Substitution of the second estimate into the first gives
\[
 |W_1(x)|\le C\int_0^1 e(s,x_2)\,\mathrm{d}s+C(\|e\|_1+\|W_1\|_1).
\]
Cauchy--Schwarz and \eqref{eq:2.5} now give $\|W_1\|_2\le C\delta$. Interchanging the coordinates yields
\begin{equation}\label{eq:2.6}
 \|W\|_2\le C\delta.
\end{equation}

\emph{Step 3. Normal component.}
Write $b=\Pi(\partial_1,\partial_2)$. Since $|b|$ is bounded away from zero, the fields
\[
 Z_\pm=\frac{\partial_1\pm\operatorname{sgn}(b)\partial_2}{\sqrt{2|b|}}
   \quad\text{satisfy}\quad\Pi(Z_\pm,Z_\pm)=\pm1.
\]
They have bounded first derivatives. For $0\le\varphi\in H_0^1(S)$, \eqref{eq:2.2} and integration by parts give
\[
 \begin{aligned}
 \pm\int_S w\varphi\,\mathrm{d}g
  &\le\int_S e\varphi|Z_\pm|^2\,\mathrm{d}g
   +\int_S\langle W,\operatorname{div}_g(\varphi Z_\pm\otimes Z_\pm)\rangle\,\mathrm{d}g\\
  &\le C(\delta+\|W\|_2)\|\varphi\|_{H^1(S)}.
 \end{aligned}
\]
For a general test function, apply both bounds to its positive and negative parts. By \eqref{eq:2.6}, $\|w\|_{H^{-1}}\le C\delta$. Together with \eqref{eq:2.3} and \eqref{eq:2.6} this proves \eqref{eq:1.4}.
\end{proof}

\section{The thickness exponent}\label{sec:3}

In the shell estimates $P=I-\mathbf n\otimes\mathbf n$ is the orthogonal projection onto $TS$. We extend $\Pi$ and surface differentials by zero in the normal direction. For ambient matrix fields, $\nabla_S$ differentiates the Cartesian entries along $S$. Put
\begin{equation}\label{eq:3.1}
 \begin{aligned}
 Y_h&=y_h\circ\pi_h,\qquad
 v_h=\int_{I_0}Y_h(\cdot,t)\,\mathrm{d}t,\qquad F_h=(I+\nabla y_h)\circ\pi_h,\\
 X&=\|F_h-I\|_{L^2(\Omega)},\qquad d=\|\operatorname{dist}(F_h,\mathrm{SO}(3))\|_{L^2(\Omega)},\qquad
 b_h=d+hX.
 \end{aligned}
\end{equation}
Norms on $\Omega$ use $\mathrm{d}g\,\mathrm{d}t$. A field on $S$ is extended constantly in $t$ when the two domains occur in the same formula.

\subsection{Two estimates on the fixed domain}\label{sec:3.1}

For almost every $t$, set $u_t(p)=p+Y_h(p,t)$. The chain rule gives
\begin{equation}\label{eq:3.2}
 \nabla_S Y_h=(F_h-I)(P+ht\Pi),\qquad (u_t)_*\tau=F_h\tau+ht(F_h-I)\Pi\tau.
\end{equation}
For a map $B$ from a plane into $\mathbb R^3$, singular value decomposition gives
$|(B^\top B)^{1/2}-I_2|=\min_{L^\top L=I_2}|B-L|$ in orthonormal coordinates.
Restricting a closest rotation to $T_pS$ therefore gives
\begin{equation}\label{eq:3.3}
 e_h(p,t):=\big|((u_t)_*^\top (u_t)_*)^{1/2}-g\big|
 \le\operatorname{dist}(F_h,\mathrm{SO}(3))+Ch|F_h-I|,\qquad
 \|e_h\|_2\le Cb_h.
\end{equation}
For almost all $t$ the slice $Y_h(\cdot,t)$ has zero trace by the lateral boundary condition. Theorem~\ref{theorem:1.1} and integration in $t$ give $\|v_h\|_{H^{-1}(S;\mathbb R^3)}\le Cb_h$, since multiplication by $\mathbf n$ preserves $H_0^1$. By \eqref{eq:3.2} and Poincar\'e's inequality, $\|v_h\|_{H_0^1(S)}\le CX$. Duality yields
\begin{equation}\label{eq:3.4}
 \|v_h\|_2^2\le\|v_h\|_{H^{-1}}\|v_h\|_{H_0^1}\le Cb_h X.
\end{equation}

We next record the local rotation estimate in a form that also applies to equality in the energy lower bound.

\begin{lemma}\label{lemma:3.1}
There is a cover of $S$ by patches $Q$ of diameter comparable to $h$, with bounded overlap and a subordinate partition of unity $\varphi_Q$ such that $|\nabla_S\varphi_Q|\le C/h$. For each $Q$ there is a constant $R_Q\in\mathrm{SO}(3)$ with
\begin{equation}\label{eq:3.5}
 \|F_h-R_Q\|_{2,Q}\le C\|\operatorname{dist}(F_h,\mathrm{SO}(3))\|_{2,Q},\qquad
 \|\cdot\|_{2,Q}=\|\cdot\|_{L^2(Q\times I_0)}.
\end{equation}
More generally, for any constant matrices $C_Q$, any $L^2$ matrix field $B$ on $\Omega$ and $A=\sum_Q\varphi_Q C_Q$,
\begin{equation}\label{eq:3.6}
 \|B-A\|_2^2+h^2\|\nabla_S A\|_2^2\le C\sum_Q\|B-C_Q\|_{2,Q}^2.
\end{equation}
\end{lemma}

\begin{proof}
Partition $J^2$ into squares of side $1/\lceil h^{-1}\rceil$, enlarge each about its center by a factor of two and intersect with $J^2$. Their images give the patches. Normalize rescaled smooth bumps that are one on the original squares and supported in the enlarged squares. This gives the stated partition, including at the boundary.

After translation and dilation by $h^{-1}$, the domains $\pi_h(Q\times I_0)$ are uniformly bi-Lipschitz images of a fixed cube. Indeed, the rescaled sides are bounded above and below, and the derivatives of the rescaled coordinate maps differ uniformly by $O(h)$ from their invertible values at the centers. Apply the geometric rigidity theorem of Friesecke, James and M\"uller \cite[Theorem~3.1]{FJM} to $\operatorname{id}+y_h$ on each physical patch. Its constant is uniform for this family. Pulling back by \eqref{eq:1.11} gives \eqref{eq:3.5}. Finally,
\[
 B-A=\sum_Q\varphi_Q(B-C_Q),\qquad
 \nabla_S A=\sum_Q(C_Q-B)\otimes\nabla_S\varphi_Q.
\]
The second equality uses $\sum_Q\nabla_S\varphi_Q=0$ pointwise. Bounded overlap and integration give \eqref{eq:3.6}.
\end{proof}

\subsection{Upper bound and optimality}\label{sec:3.2}

\begin{proof}[Proof of Theorem~\ref{theorem:1.2}]
\emph{Upper bound.}
Take $A_h=\sum_Q\varphi_Q R_Q$ from Lemma~\ref{lemma:3.1}. Then
\begin{equation}\label{eq:3.7}
 \|F_h-A_h\|_2+h\|\nabla_S A_h\|_2\le Cd.
\end{equation}
Write $L_h=(A_h-I)P$. Equations \eqref{eq:3.2} and \eqref{eq:3.7}, together with $\|\nabla_S P\|_\infty\le C$, imply
\begin{equation}\label{eq:3.8}
 \|\nabla_S Y_h-L_h\|_2+\|\nabla_S v_h-L_h\|_2\le Cb_h,\qquad
 \|\nabla_S L_h\|_2\le Cb_h/h.
\end{equation}
For any rotation $R$, $|R-I|^2\le 2|(R-I)P|^2$. Indeed, for a nonidentity rotation the two nonzero singular values of $R-I$ coincide, and the plane perpendicular to its axis intersects $T_pS$ in at least a line. Comparison with a closest rotation now gives
\[
 X\le C\bigl(\|(F_h-I)P\|_2+d\bigr)\le C\bigl(\|\nabla_S v_h\|_2+b_h\bigr).
\]
Each row of $L_h$ is tangent. Integrate by parts on $S$, using the zero trace of $v_h$, \eqref{eq:3.4} and \eqref{eq:3.8}, to obtain
\[
 \begin{aligned}
 \|\nabla_S v_h\|_2^2
 &\le \int_S \nabla_S v_h:L_h\,\mathrm{d}g+CXb_h\\
 &\le C\|v_h\|_2\|\nabla_S L_h\|_2+CXb_h
   \le Ch^{-1}b_h^{3/2}X^{1/2}+CXb_h.
 \end{aligned}
\]
Here $A:B$ denotes the Frobenius product. Young's inequality with exponents $4$ and $4/3$ gives
\[
 X^2\le \tfrac12 X^2+Ch^{-4/3}b_h^2.
\]
Thus $X\le Ch^{-2/3}d+Ch^{1/3}X$. Absorption for small $h$ and \eqref{eq:1.11} prove \eqref{eq:1.8} for every $y_h\in\mathcal H_0^1(S_h;\mathbb R^3)$.

\emph{Optimality.}
We give a local test, in the spirit of \cite{YaoLower}. Choose $0\ne\rho\in C_c^2(S)$, put $\ell=h^{1/3}$ and $\theta=x_1/\ell$, and write $b=\Pi(\partial_1,\partial_2)$. Define
\[
 z=\ell\rho\sin\theta\,\mathbf n+2\ell^2b\rho\cos\theta\,X_2,\quad
 q=D(\ell\rho\sin\theta),\quad Z(p+s\mathbf n)=z(p)-sq(p).
\]
The field $q$ is the gradient of the scalar normal component of $z$. The difference $(\nabla_S z)^\top\mathbf n-q$ is $-2\ell^2 b\rho\cos\theta\,\Pi X_2=O(\ell^2)$. Since $Dx_1=X_1$ and $\Pi=b(X_1\otimes X_2+X_2\otimes X_1)$, the leading symmetric derivative of the tangential correction cancels $\ell\rho\sin\theta\,\Pi$. Thus $\Upsilon(z)=O(\ell^2)$. As $|\nabla_S q|\le C/\ell$, the chain rule gives, uniformly,
\[
 \nabla Z=\nabla_S z-q\otimes\mathbf n+O(h/\ell),\qquad
 |\operatorname{sym}\nabla Z|\le C(\ell^2+h/\ell).
\]
The leading term $\rho\cos\theta\,X_1$ of $q$ has squared $L^2(S)$ norm tending to $\tfrac12\int_S \rho^2|X_1|^2\,\mathrm{d}g>0$ by oscillatory averaging. Since $\nabla Z\,\mathbf n=-q$, we have
\[
 h^{-1/2}\|\nabla Z\|_{L^2(S_h)}\ge c,\qquad
 h^{-1/2}\|\operatorname{sym}\nabla Z\|_{L^2(S_h)}\le Ch^{2/3}.
\]
If \eqref{eq:1.7} held with exponent $\gamma$, we could apply it to $\tau Z$, divide by $\tau^2$ and send $\tau\downarrow0$ at fixed $h$. Indeed $\operatorname{dist}(I+\tau B,\mathrm{SO}(3))/\tau\to|\operatorname{sym}B|$ by polar decomposition, and the quotient is bounded by $|B|$. The resulting linear inequality forces $c^2\le Ch^{4/3-\gamma}$. Hence $\gamma\ge4/3$.
\end{proof}

\section{Compactness and the lower bound}\label{sec:4}

We keep \eqref{eq:3.1} and put $a_h=h^{\beta/2}$. We first record the quadratic form used in the lower and upper bounds. For each matrix $B$, the polar decomposition of $I+sB$ for small $s$ and frame indifference give
\[
 \mathcal Q_3(B)=\mathcal Q_3(\operatorname{sym}B),\qquad
 c|\operatorname{sym}B|^2\le\mathcal Q_3(B)\le C|\operatorname{sym}B|^2.
\]
Indeed, the stretch is $I+s\operatorname{sym}B+O(s^2)$, $D\mathbb W(I)=0$ by minimality, and the lower bound follows by dividing (W3) by $s^2$. Extend a symmetric tangential tensor $A$ by zero in the normal direction and write $d\odot\mathbf n=\operatorname{sym}(d\otimes\mathbf n)$. Then
\begin{equation}\label{eq:4.1}
 \mathcal Q_2(p,A)=\min_{d\in\mathbb R^3}\mathcal Q_3(A+d\odot\mathbf n).
\end{equation}
The minimum is attained at a unique $d=d(p,A)$. The normal equations form a uniformly positive definite linear system because $|d\odot\mathbf n|^2\ge |d|^2/2$. Thus $d$ is linear in $A$ with coefficients depending smoothly on $\mathbf n$.

\subsection{Slices and the limit strain}\label{sec:4.1}

\begin{proof}[Proof of Theorem~\ref{theorem:1.3}\textup{(i)}]
By (W3), \eqref{eq:1.11}, Theorem~\ref{theorem:1.2} and \eqref{eq:3.3},
\begin{equation}\label{eq:4.2}
 d\le Ca_h,\qquad X\le Ca_hh^{-2/3},\qquad
 \|e_h\|_{L^2(\Omega)}\le Ca_h.
\end{equation}
In particular $\|\partial_t\eta_h\|_2\le hX/a_h\le Ch^{1/3}$, so $\|\eta_h-\widehat\eta_h\|_{L^2(\Omega)}\le Ch^{1/3}$. Applying \eqref{eq:1.4} and \eqref{eq:1.5} to $Y_h(\cdot,t)$ and integrating in $t$ gives
\begin{equation}\label{eq:4.3}
 \|\widehat\eta_h\|_{\mathcal V}+\|\Upsilon(\widehat\eta_h)\|_{L^1(S)}\le C,\qquad
 \int_\Omega|\nabla_S Y_h|^2\,\mathrm{d}g\,\mathrm{d}t\le C(a_h+a_h^2).
\end{equation}
Since $\Upsilon:\mathcal V\to H^{-1}(S;\mathcal T)$ is continuous, a subsequence of the averages converges weakly in $\mathcal V$ to some $\eta$, and its strains converge weakly in $H^{-1}$ to $\Upsilon(\eta)$. The uniform $L^1$ bound also gives weak-$*$ compactness as finite measures. Both limits coincide on compactly supported tests.

Set $U_h=(F_h^\top F_h)^{1/2}$ and use $B_h$ from \eqref{eq:1.23}. Define
\begin{equation}\label{eq:4.4}
 M_h=\frac{1}{2a_h}\int_{I_0}(\nabla_S Y_h)^\top\nabla_S Y_h\,\mathrm{d}t.
\end{equation}
We have $M_h\ge0$, $\|M_h\|_1\le C$ and $\|B_h\|_2\le C$, the last estimate following from $|U_h-I|\le\operatorname{dist}(F_h,\mathrm{SO}(3))$. Pass to a subsequence such that $M_h\,\mathrm{d}g\stackrel{*}{\rightharpoonup}\mu$ and $B_h\rightharpoonup B$ in $L^2$. We claim that
\begin{equation}\label{eq:4.5}
 \Upsilon(\widehat\eta_h)=B_h-M_h+r_h,\qquad
 \|r_h\|_1\le C(a_h+h^{1/3}+h).
\end{equation}
Indeed, the exact identity
\[
 \operatorname{sym}(F_h-I)
 =U_h-I+\tfrac12(U_h-I)^2-\tfrac12(F_h-I)^\top(F_h-I)
\]
can be restricted to tangent vectors, divided by $a_h$ and averaged. The square of $U_h-I$ contributes at most $Ca_h$ in $L^1$. By \eqref{eq:3.2}, replacing $(F_h-I)P$ by $\nabla_S Y_h$ in the linear term costs at most $ChX/a_h\le Ch^{1/3}$. For the quadratic term, the same replacement costs at most $Ch\|M_h\|_1$ since $g+ht\Pi$ has a uniformly bounded inverse. This proves \eqref{eq:4.5} and hence the identity of measures
\begin{equation}\label{eq:4.6}
 B\,\mathrm{d}g=\Upsilon(\eta)+\mu,\qquad \mu\ge0.
\end{equation}

\emph{The range $0<\beta\le8/3$.}
To verify the boundary condition \eqref{eq:1.18}, use the pointwise inequality \eqref{eq:2.2} on the slices. For $T\in\mathcal K$, integration by parts with the zero-trace field $\widehat\eta_h$ gives
\[
 L_{\widehat\eta_h}(T)=\int_S\langle\Upsilon(\widehat\eta_h),T\rangle\,\mathrm{d}g
 \le a_h^{-1}\int_\Omega e_h\,\operatorname{tr}_g T\,\mathrm{d}g\,\mathrm{d}t
 \le C\|T\|_2.
\]
The left side tends to $L_\eta(T)$ by \eqref{eq:1.17}. This proves \eqref{eq:1.18} directly for $L^2$ stresses and, together with \eqref{eq:4.6}, gives $\eta\in\mathcal Y$.

\emph{The range $\beta>8/3$.}
Here $\|M_h\|_1\le CX^2/a_h\le Ch^{\beta/2-4/3}\to0$. Thus $B=\Upsilon(\eta)\in L^2$ and \eqref{eq:4.5} proves \eqref{eq:1.23}. To recover the directional traces, let $w_{hi}=\langle\widehat W_h,\partial_i\rangle$, $w_i=\langle W,\partial_i\rangle$. By \eqref{eq:2.4},
\[
 \partial_{x_i}w_{hi}=\Upsilon(\widehat\eta_h)_{ii}+\sum_k\Gamma^k_{ii}w_{hk}.
\]
Integrate against any $\zeta\in C^1(\overline{J^2})$ in the parameter square with Lebesgue measure. The boundary term vanishes for $w_{hi}$. The right side converges against $\zeta$ by \eqref{eq:1.23} and weak $L^2$ convergence, since the coordinate density and its reciprocal are bounded. Consequently
\[
 -\int_{J^2}w_i\partial_{x_i}\zeta\,\mathrm{d}x
 =\int_{J^2}\Bigl(\Upsilon(\eta)_{ii}+\sum_k\Gamma^k_{ii}w_k\Bigr)\zeta\,\mathrm{d}x.
\]
First use interior tests to identify the $L^2$ derivative. Then use arbitrary endpoint values of $\zeta$ and one-dimensional integration by parts to conclude that both directional traces vanish. This gives $\eta\in\mathcal V_0$.
\end{proof}

\subsection{Energy and equality in the lower bound}\label{sec:4.2}

\begin{proof}[Proof of Theorem~\ref{theorem:1.3}\textup{(ii)}]
The assertion is immediate for an infinite lower limit. Otherwise take a subsequence realizing the finite lower limit and apply part~(i). The averages already have the prescribed weak limit $\eta$. Choose a measurable closest rotation $R_h$ to $F_h$ and put
\[
 G_h=(R_h^\top F_h-I)/a_h,\qquad a_h|G_h|=\operatorname{dist}(F_h,\mathrm{SO}(3)).
\]
Such a choice exists by measurable selection for a continuous minimum over the compact group $\mathrm{SO}(3)$. Differentiating the squared distance along $R_h\exp(sK)$ for skew matrices $K$ shows that $G_h$ is symmetric. This works even when $\det F_h\le0$. By \eqref{eq:4.2}, we may assume $G_h\rightharpoonup G$ in $L^2(\Omega)$. Write $\bar G=\int_{I_0}G\,\mathrm{d}t$.

On $D_h=\{a_h|G_h|\le\sqrt{a_h}\}$ the matrix $I+a_hG_h$ is positive definite for small $h$, so it equals $U_h$. Moreover, $|\Omega\setminus D_h|\le Ca_h$. A bounded $L^2$ sequence supported on sets of vanishing measure converges weakly to zero by Cauchy--Schwarz and absolute continuity of the test function's squared integral. Hence, for $\chi_h=\mathbf 1_{D_h}$,
\[
 \chi_hG_h\rightharpoonup G,\qquad
 (U_h-I)/a_h\rightharpoonup G\quad\text{in }L^2(\Omega),\qquad
 \bar G_{\mathrm{tan}}=B.
\]

On $D_h$ apply frame indifference and Taylor's formula at $I$. The integrated, scaled remainder is bounded by $\omega(\sqrt{a_h})\|G_h\|_2^2$ with $\omega(s)\to0$. On its complement use (W3). Since $J_h=1+O(h)$, this gives
\begin{equation}\label{eq:4.7}
 \frac{E_h(y_h)}{a_h^2}\ge\tfrac12\int_\Omega\mathcal Q_3(\chi_hG_h)\,\mathrm{d}g\,\mathrm{d}t
 +c\|(1-\chi_h)G_h\|_2^2-o(1).
\end{equation}
Weak lower semicontinuity, convexity in the thickness average and \eqref{eq:1.13} now imply
\begin{equation}\label{eq:4.8}
 \begin{aligned}
 \liminf_{h\to0}\frac{E_h(y_h)}{a_h^2}
 &\ge\tfrac12\int_\Omega\mathcal Q_3(G)\,\mathrm{d}g\,\mathrm{d}t
 \ge\tfrac12\int_S\mathcal Q_3(\bar G)\,\mathrm{d}g\\
 &\ge\tfrac12\int_S\mathcal Q_2(B)\,\mathrm{d}g\ge I_\beta(\eta).
 \end{aligned}
\end{equation}
The last inequality follows from \eqref{eq:4.6} for $\beta\le8/3$ and from $B=\Upsilon(\eta)$ for $\beta>8/3$.
\end{proof}

\begin{lemma}\label{lemma:4.1}
If the scaled energies converge to $I_\beta(\eta)<\infty$ in the setting of \eqref{eq:4.8}, then, along the extracted subsequence,
\begin{equation}\label{eq:4.9}
 G_h\longrightarrow G=\bar G\quad\text{strongly in }L^2(\Omega).
\end{equation}
For $\beta\le8/3$, the measure $\mu$ in \eqref{eq:4.6} is the unique minimizing correction.
\end{lemma}

\begin{proof}
All inequalities in \eqref{eq:4.8} are equalities. The difference between the first two quadratic integrals, without the factor $1/2$, equals $\int_\Omega\mathcal Q_3(G-\bar G)\,\mathrm{d}g\,\mathrm{d}t$. Positive definiteness on symmetric matrices gives $G=\bar G$. The final equality identifies the minimizer by strict convexity. By \eqref{eq:4.7} and weak lower semicontinuity, $\|(1-\chi_h)G_h\|_2\to0$ and $\int_\Omega\mathcal Q_3(\chi_hG_h)\,\mathrm{d}g\,\mathrm{d}t\to\int_\Omega\mathcal Q_3(G)\,\mathrm{d}g\,\mathrm{d}t$. The square root of this integral defines an equivalent Hilbert norm on symmetric $L^2$ fields. Weak convergence and convergence of norms give $\chi_hG_h\to G$ strongly, which proves \eqref{eq:4.9}.
\end{proof}

\section{Construction of recovery sequences}\label{sec:5}

\subsection{Extension through the thickness}\label{sec:5.1}

The same extension works for all the constructions below. We choose the unit normal to the deformed midsurface to eliminate transverse shear and then add the minimizing correction in \eqref{eq:4.1}.

\begin{lemma}\label{lemma:5.1}
Let $z_h\in C_c^2(S;\mathbb R^3)$ and $A\in C_c^1(S;\mathcal T)$. Suppose that $Z_h=\nabla_S z_h$ satisfies
\begin{equation}\label{eq:5.1}
\begin{aligned}
\|Z_h\|_\infty&=o(1),\qquad h(\|Z_h\|_\infty+\|\nabla_S Z_h\|_\infty)=o(a_h),\\
\Upsilon(z_h)+\tfrac12 Z_h^\top Z_h&=a_h A+o(a_h)\quad\text{uniformly on }S.
\end{aligned}
\end{equation}
There exist $y_h\in\mathcal H_0^1(S_h;\mathbb R^3)$ with $\widehat\eta_h=z_h/a_h$ and
\begin{equation}\label{eq:5.2}
\lim_{h\to0} a_h^{-2}E_h(y_h)=\tfrac12\int_S\mathcal Q_2(A)\,\mathrm d g.
\end{equation}
\end{lemma}

\begin{proof}
Let $N_h$ be the normal to $p\mapsto p+z_h(p)$ chosen with $N_h\cdot\mathbf n>0$. For small $h$ the map is an immersion. Normalizing the cross product of its two coordinate derivatives gives
\[
 |N_h-\mathbf n|\le C|Z_h|,\qquad
 |\nabla_S(N_h-\mathbf n)|\le C\bigl(|Z_h|+|\nabla_S Z_h|\bigr).
\]
Indeed the normal is a smooth function of the reference tangent frame and $Z_h$ near $Z_h=0$, and the difference vanishes identically there. With $d=d(p,A)$ from \eqref{eq:4.1}, set
\begin{equation}\label{eq:5.3}
 b_h'=N_h-\mathbf n+a_h d,\qquad
 y_h(p+s\mathbf n)=z_h(p)+sb_h'(p),\quad |s|<h/2.
\end{equation}
All terms vanish near the lateral boundary, and the term odd in $s$ has zero average. At $s=0$, the deformation gradient is $F_h^0=P+Z_h+(N_h+a_h d)\otimes\mathbf n$. At general $s$ its tangential part is
\[
 P+(Z_h+s\nabla_S b_h')(g+s\Pi)^{-1}P,
\]
where the inverse acts on $TS$. Its normal column is unchanged. Thus
$\|F_h-F_h^0\|_\infty\le Ch(\|Z_h\|_\infty+\|\nabla_S Z_h\|_\infty+a_h)=o(a_h)$.

The normal $N_h$ is orthogonal to the columns of $P+Z_h$ and has unit length. Consequently \eqref{eq:5.1} gives
\[
 \frac{F_h^\top F_h-I}{2a_h}=A+d\odot\mathbf n+o(1)
 \qquad\text{uniformly on }\Omega.
\]
Here the mixed entries use $(P+Z_h)^\top d=Pd+o(1)$ and the normal entry uses $N_h\cdot d=\mathbf n\cdot d+o(1)$. Since $F_h\to I$ uniformly, its polar factor is a proper rotation for small $h$. Expanding the positive square root and then $\mathbb W$ at $I$ gives
\[
 a_h^{-2}\mathbb W(F_h)=\tfrac12\mathcal Q_3(A+d\odot\mathbf n)+o(1)
 =\tfrac12\mathcal Q_2(A)+o(1).
\]
Equation \eqref{eq:1.11} proves \eqref{eq:5.2}.
\end{proof}

In particular, for any fixed $\eta\in C_c^2(S;\mathbb R^3)$, the choice $z_h=a_h\eta$ satisfies \eqref{eq:5.1} with $A=\Upsilon(\eta)$ for every $\beta>0$.

\subsection{Recovery for \texorpdfstring{$\beta>8/3$}{beta > 8/3}}\label{sec:5.2}

\begin{proof}[Proof of Theorem~\ref{theorem:1.3}\textup{(iii)} for $\beta>8/3$]
Suppose $\eta=W+w\mathbf n\in\mathcal V_0$ and $A=\Upsilon(\eta)\in L^2(S;\mathcal T)$. We first approximate in the norm $\|\eta\|_{\mathcal V_0}+\|\Upsilon(\eta)\|_2$. Write $W=\sum_i w_i X_i$ and choose $w_{ik}\in C_c^\infty(J^2)$ converging to $w_i$ in $L^2(J_{x_{3-i}};H_0^1(J_{x_i}))$. This follows by density of finite sums of products of compactly supported smooth functions of one variable in the indicated Bochner spaces. Set $W_k=\sum_i w_{ik}X_i$ and choose $f_k\in C_c^\infty(J^2)$ with $f_k\to A_{12}$ in $L^2$. Put
\[
 v_k=b^{-1}\bigl(f_k-(\operatorname{sym}DW_k)_{12}\bigr),\qquad b=\Pi(\partial_1,\partial_2).
\]
The diagonal components of $\Upsilon(W_k+v_k\mathbf n)$ converge by \eqref{eq:2.4}. Its mixed component equals $f_k$. Moreover $v_k\to w$ in $H^{-1}$, because $\operatorname{sym}DW_k\to\operatorname{sym}DW$ in $H^{-1}$ and $b^{-1}\in W^{1,\infty}$. For fixed $k$ the field $W_k$ is $C_c^1$ and $v_k$ is continuous with compact support. Approximate $W_k$ in $H^1$ and $v_k$ in $L^2$ to within $1/k$ by compactly supported $C^2$ fields. For $W_k$, smooth the ambient components and project back by $P$, which is $C^2$ by \eqref{eq:2.1}. These changes cost $O(1/k)$ in the asserted norm, since $\Upsilon(W+v\mathbf n)$ involves only $DW$ and $v$. The resulting displacements $\eta_k$ are $C_c^2$.

Apply Lemma~\ref{lemma:5.1} with $z_h=a_h\eta_k$ at fixed $k$. Choose $h_k\downarrow0$ so that for $0<h\le h_k$ the energy error in \eqref{eq:5.2} is at most $1/k$. Using the $k$th family for $h_{k+1}<h\le h_k$ proves \eqref{eq:1.24} by strong convergence of the linearized strains. Its averages are exactly $\eta_k$ on these intervals, so part (i), including \eqref{eq:1.23}, follows from the approximation and \eqref{eq:4.5}.
\end{proof}

\subsection{Recovery for \texorpdfstring{$0<\beta<2$}{0 < beta < 2}}\label{sec:5.3}

\noindent\textbf{A finite family of oscillations.}\quad
We first give a construction that will also be used in the proof of Proposition~\ref{proposition:1.1}. Let $c_j\in C_c^2(S)$ and let $\phi_j$ be linear functions of the coordinates $x_1,x_2$ for $1\le j\le N$. Write $\xi_j=\nabla_S\phi_j$ and $M=\sum_{j=1}^N c_j^2\xi_j\otimes\xi_j$. Choose wavelengths $\delta_j=\delta_j(h)>0$ such that $\delta_1\to0$ and $\delta_{j+1}/\delta_j\to0$ for $j<N$. In the following estimates $\partial_x^2$ means the ordinary second coordinate derivatives of ambient components. For a fixed $C^1$ tangential coefficient $B$, let $[B]_\delta$ denote its coordinate mollification at radius $\delta$, projected onto $TS$ by $P$. A fixed cutoff equal to one near the supports of the amplitudes can be used before mollification. On these supports
\begin{equation}\label{eq:5.4}
 \|[B]_\delta-B\|_\infty\le C\delta,\quad
 \|\partial_x[B]_\delta\|_\infty\le C,\quad
 \|\partial_x^2[B]_\delta\|_\infty\le C/\delta.
\end{equation}
Indeed $P$ is $C^2$, and one derivative of the mollifier costs $O(\delta^{-1})$ in $L^1$. This avoids differentiating the dual frame twice. Put $\widetilde\xi_j=[\xi_j]_{\delta_j}$, $\theta_j=\phi_j/\delta_j$ and define
\begin{equation}\label{eq:5.5}
\begin{aligned}
 s_j&=2c_j\cos\theta_j,\quad f_j=2\delta_j c_j\sin\theta_j,\quad
 p_j=s_j\xi_j,\quad \widetilde p_j=s_j\widetilde\xi_j,\\
 f&=\sum_j f_j,\qquad p=\sum_j p_j,\\
 V&=-\tfrac12\sum_j\delta_j c_j^2\sin(2\theta_j)\,\widetilde\xi_j
       -\sum_{i<j}f_j\widetilde p_i.
\end{aligned}
\end{equation}
Put $r_h=\delta_1+\sum_{i<j}\delta_j/\delta_i$. For fixed $c_j$ and $\phi_j$ we have, uniformly on $S$,
\begin{equation}\label{eq:5.6}
\begin{aligned}
 \nabla_S f&=p+O(\delta_1),\qquad
  \operatorname{sym}DV+\tfrac12 p\otimes p=M+O(r_h),\\
 \|f\|_\infty+\|V\|_\infty&\le C\delta_1,\qquad
  \|Df\|_\infty+\|DV\|_\infty\le C,\\
 \|\partial_x^2 f\|_\infty+\|\partial_x^2 V\|_\infty&\le C/\delta_N.
\end{aligned}
\end{equation}
Indeed, the first sum in $V$ contributes $-\sum_j c_j^2\cos(2\theta_j)\,\xi_j\otimes\xi_j+O(\delta_1)$ to $\operatorname{sym}DV$. This cancels the oscillatory part of $\tfrac12\sum_j p_j\otimes p_j$. For each $i<j$,
\[
 D(f_j\widetilde p_i)=p_i\otimes p_j+O(\delta_i+\delta_j+\delta_j/\delta_i).
\]
After symmetrization these terms cancel all mixed products. Here the primitive $f_j$ belongs to the faster wave, so that $f_jD\widetilde p_i=O(\delta_j/\delta_i)$, while $\widetilde p_i-p_i=O(\delta_i)$ by \eqref{eq:5.4}. Differentiating once more gives $|\partial_x^2(f_j\widetilde p_i)|\le C(\delta_j^{-1}+\delta_i^{-1}+\delta_j\delta_i^{-2})\le C/\delta_j$ for small $h$, proving the last estimate.

\begin{proof}[Proof of Theorem~\ref{theorem:1.3}\textup{(iii)} for $0<\beta<2$]
Let $I_\beta(\eta)<\infty$, and let $A\,\mathrm d g=\Upsilon(\eta)+\mu$ be the minimizing total strain in \eqref{eq:1.19}. By Theorem~\ref{theorem:A.1} we can choose compactly supported $C^2$ displacements $\eta_k$ and continuous compactly supported positive semidefinite fields $M_k$ with
\[
 \eta_k\longrightarrow\eta\quad\text{in }\mathcal V,\qquad
 \Upsilon(\eta_k)+M_k\longrightarrow A\quad\text{in }L^2(S;\mathcal T).
\]
We may take each $M_k$ to be a finite sum of the form used above. Indeed, for a continuous compactly supported positive semidefinite field, cover its support by finitely many coordinate neighborhoods on each of which its covariant matrix varies by at most $\varepsilon$. Choose compactly supported $C^2$ functions $\rho_\ell$ subordinate to these neighborhoods with $\sum_\ell\rho_\ell^2=1$ on the support and $\sum_\ell\rho_\ell^2\le1$ everywhere. Such functions follow by normalizing a family of bumps by the square root of their sum of squares on a neighborhood of the support and multiplying by a common cutoff. Freeze the matrix at one point of each neighborhood and take the sum of the frozen matrices weighted by $\rho_\ell^2$. The uniform error is at most $C\varepsilon$, including outside the support. Each eigenpair $(\lambda,v)$ of a frozen matrix contributes one term with $c=\sqrt{\lambda}\rho_\ell$ and $\phi=v\cdot x$. Taking $\varepsilon\to0$ with $k$ proves the reduction.

Fix $k$, write $M=M_k$ after this replacement, and put $A_k=\Upsilon(\eta_k)+M$. For $M=0$ we may take $N=1$ and $c_1=0$. Choose $\delta_j=h^{\gamma_j}$ with
\[
 \frac{\beta}{4}<\gamma_1<\cdots<\gamma_N<1-\frac{\beta}{4}.
\]
For $\beta<2$ the interval is nonempty. This gives $\delta_1/\sqrt{a_h}\to0$ and $h/(\sqrt{a_h}\,\delta_N)\to0$. With \eqref{eq:5.5} set
\[
 z_h=a_h(\eta_k+V)+\sqrt{a_h}\,f\mathbf n.
\]
By \eqref{eq:5.6}, $z_h/a_h\to\eta_k$ uniformly. For $Z_h=\nabla_S z_h$ we have
\[
 \nabla_S z_h=\sqrt{a_h}\,\mathbf n\otimes p+O(a_h),\qquad
 \|\nabla_S Z_h\|_\infty\le C\sqrt{a_h}/\delta_N=o(a_h/h).
\]
The normal displacement contributes $\sqrt{a_h}\,f\Pi=o(a_h)$ to the linearized strain. Consequently, uniformly on $S$,
\[
 \begin{aligned}
 \frac{1}{a_h}\Bigl(\Upsilon(z_h)+\tfrac12(\nabla_S z_h)^\top\nabla_S z_h\Bigr)
 &=\Upsilon(\eta_k)+\operatorname{sym}DV+\tfrac12 p\otimes p+o(1)\\
 &=A_k+o(1).
 \end{aligned}
\]
Lemma~\ref{lemma:5.1} gives clamped displacements $y_{h,k}$ with $\widehat\eta_{h,k}=z_h/a_h$ and
\[
 \lim_{h\to0}h^{-\beta}E_h(y_{h,k})=\tfrac12\int_S\mathcal Q_2(A_k)\,\mathrm d g.
\]
For each $k$ choose $h_k\downarrow0$ so that the error in this energy limit and $\|\widehat\eta_{h,k}-\eta_k\|_{\mathcal V}$ are at most $1/k$ whenever $0<h\le h_k$. Use $y_{h,k}$ for $h_{k+1}<h\le h_k$. Strong convergence of $A_k$ gives the desired energy limit. The averages converge strongly in $\mathcal V$, hence their strains converge strongly in $H^{-1}$. The uniform measure bound from part (i) and uniqueness of the distributional limit give weak-$*$ convergence of the strains as measures along the whole sequence.
\end{proof}

\section{Attainable corrections and critical equality}\label{sec:6}

\subsection{Oscillations along the asymptotic coordinates}\label{sec:6.1}

\begin{proof}[Proof of Proposition~\ref{proposition:1.1}]
First assume that $m_i=c_i^2$ with $c_i\in C_c^2(S)$. Use \eqref{eq:5.5} with $N=2$, $\phi_i=x_i$ and $\xi_i=X_i$. Put $\varepsilon=\sqrt{a_h}=h^{\beta/4}$. Choose $\delta_i=h^{\gamma_i}$ with
\begin{equation}\label{eq:6.1}
 \frac{\beta}{8}<\gamma_1<\gamma_2<1-\frac{\beta}{4}.\qquad
 \frac{\delta_1^2}{\varepsilon}\to0,\quad
 \frac{\delta_2}{\delta_1}\to0,\quad
 \frac{h}{\varepsilon\delta_2}\to0.
\end{equation}
The interval for the two exponents has length $1-3\beta/8>0$. The first limit permits cancellation of the curvature term by a tangential displacement of order $\delta_1^2$.

Write $p_i=s_iX_i$, where $s_i=2c_i\cos(x_i/\delta_i)$, and put $b=\Pi(\partial_1,\partial_2)$. Using the smoothing in \eqref{eq:5.4}, define
\[
 B_i=[bX_{3-i}]_{\delta_i},\qquad U=2\sum_{i=1}^2\delta_i^2s_i B_i.
\]
Since $\delta_i^2Ds_i=-f_iX_i+O(\delta_i^2)$ and $\Pi=2bX_1\odot X_2$, direct differentiation gives
\begin{equation}\label{eq:6.2}
 \begin{aligned}
 \operatorname{sym}DU+f\Pi&=O(\delta_1^2),\\
 \|U\|_\infty&\le C\delta_1^2,\qquad \|DU\|_\infty\le C\delta_1,\qquad
 \|\partial_x^2U\|_\infty\le C.
 \end{aligned}
\end{equation}
In fact, the leading term from the $i$th summand is $-2f_iB_i\odot X_i$ and $f_i(B_i-bX_{3-i})=O(\delta_i^2)$.

Set
\[
 z_h=\varepsilon(U+f\mathbf n)+a_h(\eta+V),\qquad A=\Upsilon(\eta)+\mu.
\]
For $Z_h=\nabla_S z_h$, \eqref{eq:5.6} and \eqref{eq:6.2} give
\[
 \begin{aligned}
 \nabla_S z_h&=\varepsilon\,\mathbf n\otimes p+O(\varepsilon\delta_1+a_h),\\
 \Upsilon(z_h)&=a_h\bigl(\Upsilon(\eta)+\operatorname{sym}DV\bigr)+O(\varepsilon\delta_1^2),\\
 \|\nabla_S Z_h\|_\infty&\le C\varepsilon/\delta_2.
 \end{aligned}
\]
Hence the scaled metric strain tends uniformly to $A$, with error bounded by $C(\delta_1^2/\varepsilon+\delta_1+\delta_2/\delta_1+\varepsilon)$. Also $h\varepsilon/\delta_2=o(a_h)$ by \eqref{eq:6.1}. This verifies \eqref{eq:5.1} and proves the energy limit \eqref{eq:1.25}.

For the convergence of the averages, integration by parts in $x_i$ gives $\|f_i\|_{H^{-1}}\le C\delta_i^2$. Indeed, $f_i=-2\delta_i^2c_i\partial_{x_i}\cos(x_i/\delta_i)$, and the derivative falls on the product of the test function, the amplitude and the coordinate area density. Consequently
\[
 \|\widehat\eta_h-\eta\|_{\mathcal V}\le C(\delta_1+\delta_1^2/\varepsilon)\longrightarrow0.
\]
Continuity into $H^{-1}$ and the measure bound in \eqref{eq:4.3} give both strain convergences in Theorem~\ref{theorem:1.3}(i).

For general nonnegative $m_i$, approximate $\sqrt{m_i}$ uniformly by compactly supported $C^2$ functions $c_{ik}$, with supports in a fixed compact subset of $S$. Then $c_{ik}^2\to m_i$ uniformly. Apply the construction at fixed $k$ and choose a diagonal family with errors in energy and in the $\mathcal V$ norm at most $1/k$, as in Section~\ref{sec:5.3}. Continuity of the integral of $\mathcal Q_2$ in $L^2$ and \eqref{eq:4.3} give all the conclusions. No derivative of $\sqrt{m_i}$ at its zeros is required.
\end{proof}

\subsection{Equality at \texorpdfstring{$\beta=8/3$}{beta = 8/3}}\label{sec:6.2}

\begin{proof}[Proof of Proposition~\ref{proposition:1.2}]
Here $a_h=h^{4/3}$. If $\mu_0=0$, take $z_h=a_h\eta$ in Lemma~\ref{lemma:5.1}. The average is exactly $\eta$, and the energy limit is the minimum in \eqref{eq:1.19}.

Conversely, suppose \eqref{eq:1.26} holds. Take the subsequence and rotations used in \eqref{eq:4.7}. Lemma~\ref{lemma:4.1} gives $G_h\to G(p)$ strongly in $L^2(\Omega)$ and
\begin{equation}\label{eq:6.3}
 G_{\mathrm{tan}}\,\mathrm d g=\Upsilon(\eta)+\mu_0.
\end{equation}
The estimate $\|F_h-I\|_2\le C\sqrt{a_h}$ and $\|F_h-R_h\|_2=O(a_h)$ show that $R_h\to I$ in $L^2$. Since the rotations are uniformly bounded, $\|(R_h-I)G\|_2\to0$ by approximation of the fixed $L^2$ field $G$ by bounded fields. Therefore
\begin{equation}\label{eq:6.4}
 D_h'=F_h-R_h-a_h G=a_h\bigl(R_h(G_h-G)+(R_h-I)G\bigr),\qquad
 \|D_h'\|_2=o(a_h).
\end{equation}

\emph{Improved rotation estimate.} For a patch $Q$ from Lemma~\ref{lemma:3.1}, let $G_Q$ be the average of the Cartesian matrix $G$ over $Q$. In physical coordinates the map
\[
 z\longmapsto z+y_h(z)-a_h G_Qz
\]
has gradient $F_h-a_h G_Q$ after pullback. Its distance from $\mathrm{SO}(3)$ is at most $|D_h'|+a_h|G-G_Q|$, by comparison with $R_h$. Applying \eqref{eq:3.5} to this map and using the triangle inequality, we obtain a constant rotation $S_Q$ such that
\begin{equation}\label{eq:6.5}
 \|R_h-S_Q\|_{2,Q}\le C\bigl(\|D_h'\|_{2,Q}+a_h\|G-G_Q\|_{L^2(Q)}\bigr).
\end{equation}
The subtraction of a constant matrix preserves the gradient structure. The independence of $G$ from $t$ is essential here.

Let $N$ bound the overlap of the patches, uniformly in $h$. For any continuous matrix field $G^*$ on $\overline S$, let $\omega_{G^*}$ be its modulus of continuity. Since the mean is the best constant approximation in $L^2(Q)$ and $\operatorname{diam}Q\le Ch$, comparison with the mean of $G^*$ on each patch gives
\[
 \sum_Q\|G-G_Q\|_{L^2(Q)}^2
 \le 2N\|G-G^*\|_{L^2(S)}^2+2N|S|\,\omega_{G^*}(Ch)^2.
\]
First let $h\to0$ and then approximate $G$ in $L^2(S)$ by such fields $G^*$. The sum on the left tends to zero. Squaring and summing \eqref{eq:6.5}, we obtain from \eqref{eq:6.4}
\[
 \sum_Q\|R_h-S_Q\|_{2,Q}^2
 \le CN\|D_h'\|_{L^2(\Omega)}^2+
 C a_h^2\sum_Q\|G-G_Q\|_{L^2(Q)}^2=o(a_h^2).
\]
Apply \eqref{eq:3.6} with $B=R_h$ and $C_Q=S_Q$. The resulting matrix field $A_h=\sum_Q\varphi_Q S_Q$ need not take values in $\mathrm{SO}(3)$. It satisfies
\begin{equation}\label{eq:6.6}
 \|R_h-A_h\|_{L^2(\Omega)}+h\|\nabla_S A_h\|_{L^2(S)}=o(a_h).
\end{equation}

\emph{Vanishing of the quadratic strain.} Since $v_h=a_h\widehat\eta_h$ and $v_h$ has zero trace,
\[
 \|v_h\|_{H^{-1}}\le Ca_h,\qquad
 \|v_h\|_{H_0^1}\le C\sqrt{a_h},\qquad
 \|v_h\|_2\le Ca_h^{3/4}=Ch.
\]
Set $L_h=(A_h-I)P$ with $P=I-\mathbf n\otimes\mathbf n$. By \eqref{eq:3.2} and \eqref{eq:6.6},
\[
 \begin{aligned}
 \|\nabla_S Y_h-L_h\|_2&\le C(a_h+h\sqrt{a_h})=O(a_h),\\
 \|\nabla_S L_h\|_2&\le C\bigl(\|\nabla_S A_h\|_2+\|A_h-I\|_2\bigr)=o(a_h/h),
 \end{aligned}
\]
where $\sqrt{a_h}=o(a_h/h)$. As $L_h$ is independent of $t$, integration by parts as in Section~\ref{sec:3} gives
\[
 \begin{aligned}
 \|\nabla_S Y_h\|_2^2&=\int_S\nabla_S v_h:L_h\,\mathrm d g+O(a_h^{3/2})\\
 &\le C\|v_h\|_2\|\nabla_S L_h\|_2+O(a_h^{3/2})=o(a_h).
 \end{aligned}
\]
Thus $M_h\to0$ in $L^1$ by \eqref{eq:4.4}. Equations \eqref{eq:4.6} and \eqref{eq:6.3} force $\mu_0=0$.
\end{proof}

The improvement in \eqref{eq:6.6} uses equality in the energy lower bound. The general bound \eqref{eq:3.7} alone would give only $O(a_h)$ in the last estimate for $\|\nabla_S Y_h\|_2^2$. The proposition therefore characterizes attainment of the proposed lower bound at this scale. The full critical functional remains to be determined.

\appendix
\section{Compactly supported approximation of relaxed strains}\label{sec:A}

Write $\mathcal H=L^2(S;\mathcal T)$, and let $(\cdot,\cdot)_2$ denote the $L^2$ inner product of fields of the same type. We use the test spaces $\mathcal D,\mathcal K$ and the functional $L_\eta$ from \eqref{eq:1.16} and \eqref{eq:1.17}. The approximation below preserves positivity and controls the sum of the linearized strain and its correction, even when the two summands are singular.

\begin{theorem}\label{theorem:A.1}
Let $\eta=W+w\mathbf n\in\mathcal Y$ and fix any $\mu\in\mathcal M_+(S;\mathcal T)$ such that $\Upsilon(\eta)+\mu=A\,\mathrm d g$ for some $A\in\mathcal H$. There exist
\[
 W_k\in C_c^2(S;TS),\qquad w_k\in C_c^2(S),\qquad
 P_k\in C_c^2(S;\mathcal T),\qquad P_k\ge0,
\]
such that, with $\eta_k=W_k+w_k\mathbf n$ and $A_k=\Upsilon(\eta_k)+P_k$,
\begin{equation}\label{eq:A.1}
 \begin{aligned}
 \eta_k&\longrightarrow\eta &&\text{in }\mathcal V,\\
 A_k&\longrightarrow A &&\text{in }\mathcal H,\\
 P_k\,\mathrm d g&\longrightarrow\mu &&\text{in }H^{-1}(S;\mathcal T),\\
 P_k\,\mathrm d g&\overset{*}{\rightharpoonup}\mu &&\text{in }\mathcal M(S;\mathcal T).
 \end{aligned}
\end{equation}
The first three convergences are strong. The last one is tested against continuous tensor fields vanishing at the boundary. If the chart is smooth, all three approximating fields can be chosen smooth.
\end{theorem}

\begin{proof}
\emph{Step 1. Testing with positive semidefinite stresses.} We claim that
\begin{equation}\label{eq:A.2}
 L_\eta(T)\le(A,T)_2\qquad(T\in\mathcal K).
\end{equation}
For $T\in C_c^1(S;\mathcal T)$ with $T\ge0$, the gap in \eqref{eq:A.2} is $\int_S\langle T,\mathrm d\mu\rangle\ge0$. To pass to nonsmooth tests we use the norm
\[
 \|T\|_{\mathcal D}=\|T\|_2+\|\operatorname{div}_g T\|_2+\|\langle\Pi,T\rangle\|_{H^1(S)}.
\]

First suppose $T\in\mathcal K$ has compact support in $S$. In the asymptotic chart write $T^{ij}$ for its contravariant components and $b=\Pi(\partial_1,\partial_2)$. Since $\langle\Pi,T\rangle=2bT^{12}$ and $b$ is $C^1$ and nonzero near the support, $T^{12}\in H_0^1(J^2)$. Moreover,
\[
 (\operatorname{div}_g T)^i=\partial_{x_j}T^{ij}+\Gamma^i_{jk}T^{kj}+\Gamma^j_{jk}T^{ik},
\]
where repeated indices are summed. Thus each row divergence $\sum_j\partial_{x_j}T^{ij}$ belongs to $L^2(J^2)$. Extend the matrix $(T^{ij})$ by zero and convolve it with a nonnegative smooth mollifier of radius $\varepsilon$. The matrix remains positive semidefinite, and the resulting $C^1$ tensor $T_\varepsilon$ has compact support in $S$ for small $\varepsilon$. Convolution commutes with the row divergences, and the mixed component converges in $H^1$. The two coordinate identities above give $T_\varepsilon\to T$ in $\mathcal D$. Since $L_\eta$ is continuous in this norm, \eqref{eq:A.2} follows for compactly supported $T$.

For arbitrary $T\in\mathcal K$ choose $\chi_j\in C_c^2(S)$ with $0\le\chi_j\le1$ and $\chi_j\to1$ pointwise. Both $\chi_j T$ and $(1-\chi_j)T$ belong to $\mathcal K$. By homogeneity, the finite supremum $m(\eta)$ in \eqref{eq:1.18} satisfies
\begin{equation}\label{eq:A.3}
 L_\eta(F)\le m(\eta)\|F\|_2\qquad(F\in\mathcal K).
\end{equation}
Applying the compactly supported case to the first piece and \eqref{eq:A.3} to the second yields
\[
 L_\eta(T)\le(A,\chi_j T)_2+m(\eta)\|(1-\chi_j)T\|_2.
\]
Dominated convergence proves \eqref{eq:A.2}. This argument requires no bound on $D\chi_j$ uniform in $j$.

\emph{Step 2. Separation of the cone.} In the real Hilbert space $\mathcal V\times\mathcal H$ consider the convex cone
\[
 \mathcal C=\{(\xi,\Upsilon(\xi)+P):\xi=V+v\mathbf n,\quad
 V,v,P\text{ of class }C_c^2,\quad P\ge0\},
\]
where $V$ is tangent and $P$ is symmetric. Every continuous linear functional on this product has the form
\[
 \ell(\xi,B)=(V,f)_2+\langle v,\psi\rangle_{H^{-1},H_0^1}+(B,T)_2
\]
for some $f\in L^2(S;TS)$, $\psi\in H_0^1(S)$ and $T\in\mathcal H$. Suppose $\ell\ge0$ on $\mathcal C$. Taking $\xi=0$ gives $T\ge0$ almost everywhere, by testing with nonnegative multiples of the rank-one tensors $P_{\mathrm{tan}}a\otimes P_{\mathrm{tan}}a$ for $a\in\mathbb Q^3$, with $P_{\mathrm{tan}}=I-\mathbf n\otimes\mathbf n$ of class $C^2$. Taking $P=0$ and using both signs of $\xi$ gives
\[
 f=\operatorname{div}_g T,\qquad
 \psi=-\langle\Pi,T\rangle\quad\text{in distributions}.
\]
In particular $T\in\mathcal K$ and $\ell(\eta,A)=(A,T)_2-L_\eta(T)\ge0$ by \eqref{eq:A.2}.

If $(\eta,A)$ lay outside the norm closure $\overline{\mathcal C}$ in $\mathcal V\times\mathcal H$, the Hahn--Banach separation theorem would give a continuous linear functional $\ell$ with
\[
 \ell(\eta,A)<\inf_{z\in\overline{\mathcal C}}\ell(z).
\]
Since $\overline{\mathcal C}$ is a cone containing zero, the finite lower bound forces $\ell\ge0$ on $\overline{\mathcal C}$ and the infimum is zero. This contradicts the preceding inequality $\ell(\eta,A)\ge0$ for every functional nonnegative on $\mathcal C$. Thus $(\eta,A)\in\overline{\mathcal C}$. Choosing $(\eta_k,A_k)\in\mathcal C$ within $1/k$ of $(\eta,A)$ in the product norm gives the first two convergences in \eqref{eq:A.1}.

\emph{Step 3. Convergence of the corrections.} The map $\Upsilon:\mathcal V\to H^{-1}(S;\mathcal T)$ is continuous by \eqref{eq:1.17} applied to $H_0^1$ test tensors. Hence
\[
 P_k\,\mathrm d g-\mu=(A_k-A)\,\mathrm d g-\Upsilon(\eta_k-\eta)
 \longrightarrow0\quad\text{in }H^{-1}(S;\mathcal T).
\]
To bound the total variations, use the tensor $T_0=\sum_{i=1}^2\partial_i\otimes\partial_i$, identifying vectors and covectors by $g$. The regularity of the chart up to the boundary gives $T_0\ge cg$ for some $c>0$ and $\operatorname{div}_g T_0\in L^2$. By A1, $\langle\Pi,T_0\rangle=0$, so $T_0\in\mathcal K$. Positivity gives
\[
 \begin{aligned}
 c\int_S|P_k|\,\mathrm d g\le c\int_S\operatorname{tr}_gP_k\,\mathrm d g
 &\le(P_k,T_0)_2\\
 &=(A_k,T_0)_2+(W_k,\operatorname{div}_g T_0)_2\le C.
 \end{aligned}
\]
Together with distributional convergence, this uniform bound implies weak-$*$ convergence of the measures by uniform approximation of $C_0$ test tensors by compactly supported $C^2$ fields. This last density statement follows by smoothing ambient components and projecting both tensor slots onto the tangent plane.

When the chart is smooth, in Step~2 take the cone generated by $C_c^\infty$ fields. The same tests with smooth amplitudes determine its polar, so the argument gives the smooth version as well.
\end{proof}

\noindent\textbf{The least-norm characterization of \textnormal{\eqref{eq:1.18}}.}\quad
For completeness, suppose $m=m(\eta)<\infty$. In the weakly compact ball $\{B\in\mathcal H:\|B\|_2\le m\}$ impose the closed constraints $(B,T)_2\ge L_\eta(T)$ for $T\in\mathcal K$. If a finite family $T_1,\ldots,T_N$ were infeasible, the compact convex set of vectors $\bigl((B,T_i)_2-L_\eta(T_i)\bigr)_{i=1}^N$ obtained from the ball would be disjoint from $[0,\infty)^N$. Strict separation would give coefficients $\lambda_i\ge0$ such that $T=\sum_i\lambda_i T_i\in\mathcal K$ satisfies
\[
 m\|T\|_2=\sup_{\|B\|_2\le m}(B,T)_2<L_\eta(T),
\]
contrary to \eqref{eq:A.3}. Compactness now gives a simultaneous solution. Conversely every solution has norm at least $m$ by Cauchy--Schwarz. This proves the least-norm characterization.

\section{Necessity of a uniform lower bound on the stress}\label{sec:B}

In this appendix only the regular chart in A1 and the stated curvature assumption are
imposed on $S$. In particular we do not assume the existence of an equilibrium stress.

\begin{theorem}\label{theorem:B.1}
Under these geometric assumptions, \eqref{eq:1.4} holds if and only if there exists an $L^2$
equilibrium stress satisfying \eqref{eq:1.2}. In fact, the estimate for $\|\Upsilon(y)\|_1$ alone in \eqref{eq:1.4} implies the
existence of such a stress.
\end{theorem}

\begin{proof}
Sufficiency was proved in Section~\ref{sec:2}. Suppose now that the strain estimate holds.
Let $\xi\in C_c^2(S;\mathbb R^3)$ and let $M$ range over all finite sums
\[
 M=\sum_{j=1}^N c_j^2 D\phi_j\otimes D\phi_j,\qquad
 c_j\in C_c^2(S),\qquad \phi_j=v_j\cdot x,\quad v_j\in\mathbb R^2.
\]
These sums form a convex cone. We will show that
\begin{equation}\label{eq:B.1}
 \int_S\operatorname{tr}_g M\,\mathrm dg
 \le C_*\|\Upsilon(\xi)+M\|_2
\end{equation}
with $C_*$ independent of the representation and of $\xi$.

Use only the surface formulas \eqref{eq:5.5}--\eqref{eq:5.6}. For a small parameter $\tau>0$, choose
$\delta_j=\tau^{j+1}$ and set $z_\tau=\tau^2(\xi+V)+\tau f\mathbf n$. Then
$z_\tau/\tau^2\to\xi$ uniformly and
\[
 \frac{(\operatorname{id}+z_\tau)_*^\top(\operatorname{id}+z_\tau)_*-g}{2\tau^2}
 =\Upsilon(\xi)+M+o(1)
\]
uniformly. Indeed, $f\Pi/\tau=O(\delta_1/\tau)=o(1)$ and
$\nabla_S z_\tau/\tau=\mathbf n\otimes p+o(1)$. Expanding
the square root at $g$ gives the same uniform limit for
$\tau^{-2}\bigl[((\operatorname{id}+z_\tau)_*^\top(\operatorname{id}+z_\tau)_*)^{1/2}-g\bigr]$.
Since $\Upsilon(z_\tau)/\tau^2\to\Upsilon(\xi)$ in distributions, testing against compactly supported tensors of
pointwise norm at most one gives
\[
 \|\Upsilon(\xi)\|_1
 \le\liminf_{\tau\to0}\tau^{-2}\|\Upsilon(z_\tau)\|_1
 \le C\|\Upsilon(\xi)+M\|_2.
\]
Inequality \eqref{eq:B.1} follows from $\operatorname{tr}_g M\le\sqrt2|M|$, the triangle inequality and Cauchy--Schwarz.
No compactness or recovery theorem for shells has been used.

In $L^2(S;\mathcal T)$ consider the nonempty convex set
\[
 \mathcal E=\left\{\Upsilon(\xi)+M:\xi,M\text{ as above},\quad
 \int_S\operatorname{tr}_g M\,\mathrm dg=1\right\}.
\]
By \eqref{eq:B.1}, its closure is separated from the origin. If $B_0$ is the nearest point of this closure to
zero, then $\mathcal P=B_0/\|B_0\|_2^2$ satisfies $(\mathcal P,B)_2\ge1$ on $\mathcal E$. Varying $\xi$ by arbitrary real multiples
with $M$ fixed shows that $(\mathcal P,\Upsilon(\xi))_2=0$ for every such $\xi$. Tangential tests obtained by
projecting compactly supported $C^2$ ambient fields, together with normal tests $v\mathbf n$, give
$\operatorname{div}_g\mathcal P=0$ and $\langle\mathcal P,\Pi\rangle=0$ in distributions. By homogeneity, $(\mathcal P-g,M)_2\ge0$ for every
sum above. Take one summand with $v_j$ rational and arbitrary compactly supported $c_j$.
This gives $(\mathcal P-g)(D\phi_j,D\phi_j)\ge0$ almost everywhere, by localization. Intersecting the
countably many full-measure sets and using density of the rational directions gives $\mathcal P\ge g$
almost everywhere.
\end{proof}

\section{An equilibrium stress that degenerates on two curves}\label{sec:C}

\begin{proposition}\label{proposition:C.1}
There is a smooth embedded patch of strictly negative Gaussian curvature with
global asymptotic coordinates and a bounded equilibrium stress that is positive definite almost
everywhere. No $L^2$ equilibrium stress on this patch satisfies \eqref{eq:1.2}. Consequently, the quantitative
estimate \eqref{eq:1.4} fails on this patch.
\end{proposition}

\begin{proof}
\emph{The surface.} On $(-1,1)^2$ consider the polynomial parametrization
\[
 r(x,y)=\left(x+\frac{y^3}{3},\,y-\frac{x^3}{3},\,xy+\frac{y^4-x^4}{6}+\frac{x^3y^3}{9}\right).
\]
The first two components have Jacobian $d=1+x^2y^2$. They define an injective map on the
plane. Indeed, two points with the same image and $x>x'$ would satisfy both $y<y'$ and
$y>y'$. Thus the chart extends smoothly and regularly past the closed square. An affine
rescaling of each variable gives the parameter domain $(0,1)^2$. With
\[
 N=(-y-x^3/3,-x+y^3/3,1),\qquad \mathbf n=N/|N|,
\]
one has $N\cdot r_x=N\cdot r_y=0$. Differentiating $N$ gives
\[
 \Pi_{11}=\Pi_{22}=0,\qquad \Pi_{12}=-d/|N|.
\]
In particular, the Gaussian curvature is strictly negative.

\emph{The equilibrium equations.} Identify a symmetric tensor $P$ with its contravariant form.
Since $P:\Pi=0$, it has the representation $P=P^{11}r_x\otimes r_x+P^{22}r_y\otimes r_y$.
Write $j=|r_x\times r_y|$ and set $p_i=djP^{ii}$, with no summation. The identities
\[
 r_{xx}=\frac{2xy^2}{d}r_x-\frac{2x}{d}r_y,\qquad
 r_{yy}=\frac{2y}{d}r_x+\frac{2x^2y}{d}r_y
\]
give the Christoffel symbols. The divergence equation
$\partial_i(jP^{ii})+j\sum_{k=1}^2\Gamma^i_{kk}P^{kk}=0$ for each
$i$ becomes the distributional system
\begin{equation}\label{eq:C.1}
 \partial_x p_1=-\frac{2y}{d}p_2,\qquad \partial_y p_2=\frac{2x}{d}p_1.
\end{equation}
The change of basis and the scalar factors $d$ and $j$ are uniformly nondegenerate on the
closed square.

\emph{A positive solution almost everywhere.} For $\sigma=\operatorname{sgn}(xy)$ define
\[
 p_1^*=\frac{|y|(1-\sigma x^2)}d,\qquad
 p_2^*=\frac{|x|(1+\sigma y^2)}d.
\]
Both functions are bounded by $2$ and strictly positive off the two coordinate axes. In each
quadrant,
\[
 \partial_x p_1^*=-\frac{2x|y|(\sigma+y^2)}{d^2}=-\frac{2y}d p_2^*,\qquad
 \partial_y p_2^*=\frac{2y|x|(\sigma-x^2)}{d^2}=\frac{2x}d p_1^*.
\]
Continuity across the axes gives \eqref{eq:C.1} on the whole square. Hence $P_*^{ii}=p_i^*/(dj)$ defines
the claimed stress.

\emph{Exclusion of every uniformly positive stress.} Suppose such a stress existed. Uniform
regularity of the chart would give $p_i\ge c>0$ almost everywhere for both components
of its solution of \eqref{eq:C.1}. By that system and Fubini's theorem, $p_1(\cdot,y)$ and $p_2(x,\cdot)$ have
absolutely continuous representatives on almost every corresponding closed interval, with
endpoint values at least $c$. The explicit solution satisfies
\[
 p_1^*(\operatorname{sgn} y,y)=0,\qquad
 p_2^*(x,-\operatorname{sgn} x)=0\qquad (xy\ne0).
\]
If $p_i\ge\lambda p_i^*$ for both $i$ and some $\lambda\ge0$, the difference $q=p-\lambda p^*$ is a nonnegative
solution of \eqref{eq:C.1}. For $y>0$, $q_1(\cdot,y)$ is nonincreasing, and for $y<0$ it is nondecreasing. Its
minimum is therefore at $x=\operatorname{sgn}y$, where it is at least $c$. Likewise, $q_2(x,\cdot)$ has its minimum
at $y=-\operatorname{sgn}x$, with value at least $c$. Thus
\[
 p_i\ge\lambda p_i^*+c\ge(\lambda+c/2)p_i^*,\qquad i=1,2.
\]
Starting with $\lambda=0$ and iterating contradicts the finiteness of $p_i$ almost everywhere. The
last assertion follows from Theorem~\ref{theorem:B.1}.
\end{proof}

\section{Negatively curved ruled patches}\label{sec:D}

Let $J=(0,1)$ and let
\begin{equation}\label{eq:D.1}
 r(s,t)=\sigma(s)+t\,\delta(s),\qquad (s,t)\in\overline{J^2},\qquad S=r(J^2).
\end{equation}
Assume that $r$ is a smooth embedding on a neighborhood of the closed square and that
the Gaussian curvature is strictly negative on $\overline S$. The curves $s=\operatorname{const}$ are straight rulings.
The question is whether the other family of asymptotic curves is compatible with the two
remaining sides of the patch.

\subsection{Coordinates and equilibrium stress}\label{sec:D.1}

\begin{proposition}\label{proposition:D.1}
Every patch \eqref{eq:D.1} has a smooth global asymptotic parametrization $\alpha:\omega\to S$
on a domain of the form
\begin{equation}\label{eq:D.2}
 \omega=\{(x,y):x\in J,\ y_-(x)<y<y_+(x)\},\qquad
 y_\pm\in C^\infty([0,1]),
\end{equation}
with $\min_{[0,1]}(y_+-y_-)>0$. The chart extends as a smooth embedding past $\overline\omega$. There is a smooth
symmetric stress $\mathcal P$ on $\overline S$ satisfying
\begin{equation}\label{eq:D.3}
 \operatorname{div}_g\mathcal P=0,\qquad\langle\mathcal P,\Pi\rangle=0,\qquad
 cg\le\mathcal P\le Cg\quad (0<c\le C).
\end{equation}
Thus $\mathrm{A2}^+$ holds. The whole patch satisfies the square condition $\mathrm{A1}$ if and only if
\begin{equation}\label{eq:D.4}
 \Pi(r_s,r_s)(s,0)=\Pi(r_s,r_s)(s,1)=0\qquad (0\le s\le1).
\end{equation}
\end{proposition}

\begin{proof}
\emph{The two asymptotic directions.} Since $r_{tt}=0$, the field $Y=r_t$ satisfies $D_Y Y=0$ and
$\Pi(Y,Y)=0$. With $j=|r_s\times r_t|$ the Gauss equation reads $\kappa=-\Pi(r_s,r_t)^2/j^2$. Consequently
\begin{equation}\label{eq:D.5}
 a=-\frac{\Pi(r_s,r_s)}{2\Pi(r_s,r_t)},\qquad X=r_s+ar_t
\end{equation}
are smooth up to the boundary. We have $\Pi(X,X)=0$ and $X,Y$ are linearly independent
everywhere on the closed patch.

\emph{A single characteristic flow.} Choose $\widetilde a\in C_c^\infty(\mathbb R^2)$ agreeing with $a$ near $\overline{J^2}$. Solve
\[
 \partial_x F(x,y)=\widetilde a(x,F(x,y)),\qquad F(0,y)=y.
\]
The flow exists globally, and
\[
 F_y(x,y)=\exp\left(\int_0^x\partial_t\widetilde a(\xi,F(\xi,y))\,\mathrm d\xi\right)>0.
\]
For fixed $x$, $F(x,\cdot)$ is a diffeomorphism of $\mathbb R$ onto itself, since sufficiently large $|y|$ give
constant trajectories. Write $\chi(x,\cdot)=F(x,\cdot)^{-1}$. The change of variables $(s,t)\mapsto(s,\chi(s,t))$
maps $J^2$ diffeomorphically onto \eqref{eq:D.2} with $y_-(x)=\chi(x,0)$ and $y_+(x)=\chi(x,1)$. The
width has a positive minimum by compactness. On this domain,
\begin{equation}\label{eq:D.6}
 \alpha(x,y)=r(x,F(x,y)),\qquad \alpha_x=X,\qquad\alpha_y=F_yY,
\end{equation}
where the fields on the right are evaluated at $\alpha(x,y)$. Extending $a$ keeps the flow defined
even if a trajectory leaves the square and later reenters it.

\emph{A uniformly positive stress.} We work in the original variables $(s,t)$, so $X$ acts on scalars
as $\partial_s+a\partial_t$ and $Y$ as $\partial_t$. Define smooth coefficients $c_1,c_2$ by $D_X X=c_1X+c_2Y$. Set
\[
 \mathcal P=uX\otimes X+vY\otimes Y.
\]
The contraction with $\Pi$ vanishes for all $u,v$. The identity
$\operatorname{div}_g(Z\otimes Z)=D_Z Z+(\operatorname{div}_g Z)Z$
and $\operatorname{div}_g Y=j^{-1}\partial_t j$ give
\begin{equation}\label{eq:D.7}
 \operatorname{div}_g\mathcal P=
 \bigl[Xu+(c_1+\operatorname{div}_g X)u\bigr]X+\bigl[j^{-1}\partial_t(jv)+c_2u\bigr]Y.
\end{equation}
Extend $-(c_1+\operatorname{div}_g X)$ in the parameter plane to a smooth compactly supported function
$f$ agreeing with it near the square. Define
\[
 u(s,t)=\exp\left(\int_0^s f(\xi,F(\xi,\chi(s,t)))\,\mathrm d\xi\right).
\]
Since $\chi(s,F(s,y))=y$, differentiation along the flow gives $X\log u=-(c_1+\operatorname{div}_g X)$ on
the patch. Next set
\[
 v(s,t)=\frac{1}{j(s,t)}
 \left(K-\int_0^t j(s,\tau)c_2(s,\tau)u(s,\tau)\,\mathrm d\tau\right),\qquad
 K>1+\|jc_2u\|_\infty.
\]
Both coefficients in \eqref{eq:D.7} vanish. The function $u$ has a positive minimum, and $jv\ge1$. The
frame $X,Y$ is uniformly nondegenerate on the compact patch, proving \eqref{eq:D.3}.

\emph{The square condition.} If \eqref{eq:D.4} holds, then $a(s,0)=a(s,1)=0$. Uniqueness of the flow
gives $F(x,0)=0$ and $F(x,1)=1$ for $0\le x\le1$. Hence $\omega=J^2$ in \eqref{eq:D.6}. Conversely,
a chart as in A1 gives a regular change of coordinates between the two closed squares.
Its derivative maps boundary tangent cones isomorphically, so it maps corners to corners
and open sides to open sides. Each side of the asymptotic square is an asymptotic curve
by continuity. In particular the two sides $t=0,1$ of \eqref{eq:D.1} are asymptotic. This is exactly
\eqref{eq:D.4}.
\end{proof}

\begin{remark}[Two patches of the same surface]
For $R(x,y)=(x,y,xy)$, put $q=(1+x^2+y^2)^{1/2}$.
With the upward normal, $\Pi_{11}=\Pi_{22}=0$, $\Pi_{12}=-1/q$ and $\kappa=-q^{-4}$. The patch $R(J^2)$
satisfies A1. For the ruled patch
\[
 r(s,t)=R(s,s+t)=(s,s+t,s(s+t)),
\]
one has $\Pi(r_s,r_s)=-2/q$ and $a=-1$. The coordinates $(x,y)=(s,s+t)$ give the
parallelogram $0<x<1$, $x<y<x+1$. By \eqref{eq:D.4} this patch admits no chart as in A1
with exactly that image. Both patches have the explicit stress $q^{-1}(R_x\otimes R_x+R_y\otimes R_y)$.
Indeed $R_{xx}=R_{yy}=0$ and the area density in these coordinates is $q$.
\end{remark}

\subsection{Consequences for the clamped shell}\label{sec:D.2}

The boundary of the strip matters for the directional traces in the linear regime. Write
$(x_1,x_2)=(x,y)$, $\partial_i=\alpha_{x_i}$, and let $X_i$ be the metric-dual frame. For a scalar $f$ on $\omega$ write $f^0$
for its extension by zero to $\mathbb R^2$, and set
\begin{equation}\label{eq:D.8}
 \begin{aligned}
 H_{i,0}(\omega)&=\{f\in L^2(\omega):\partial_{x_i}f^0\in L^2(\mathbb R^2)\},\\
 \mathcal V_0(\omega)&=\{\eta=W+w\mathbf n\in\mathcal V:
 \langle W,\partial_i\rangle\circ\alpha\in H_{i,0}(\omega),\ i=1,2\}.
 \end{aligned}
\end{equation}
The derivatives are distributional. For $\omega=J^2$, slicing in $x_i$ gives exactly the space $\mathcal V_0$ of
Section~\ref{sec:1.4}.

\begin{proposition}\label{proposition:D.2}
For every ruled patch \eqref{eq:D.1}, the conclusions of Theorems~1.1 and~1.2 hold.
Under the material assumptions of Section~\ref{sec:1.3}, the conclusions of Theorem~\ref{theorem:1.3} and Propositions~1.1
and~1.2 hold with the chart \eqref{eq:D.6} and with $\mathcal V_0(\omega)$ in place of $\mathcal V_0$.
\end{proposition}

\begin{proof}
\emph{Surface rigidity.} The stress \eqref{eq:D.3} gives Step~1 of the proof of Theorem~\ref{theorem:1.1}. For Step~2
let $W_i,E_{ii},e$ have the meanings used there, pulled back to $\omega$. In a rectangle $B=I_1\times I_2$
containing $\overline\omega$, the zero extensions satisfy
\[
 \partial_{x_i}W_i^0=E_{ii}^0+\sum_k(\Gamma^k_{ii})^0W_k^0,\qquad
 E_{ii}^0\le Ce^0.
\]
The zero trace of $W_i$ ensures that no boundary measure occurs. The coordinate lines $x=\operatorname{const}$
are straight rulings, so $\Gamma^1_{22}=0$ by \eqref{eq:D.6}. Using the bounded integrating factors of
Section~\ref{sec:2} and both endpoints of each interval gives
\[
 \begin{aligned}
 |W_2^0(x,y)|&\le C\int_{I_2}e^0(x,\tau)\,\mathrm d\tau,\\
 |W_1^0(x,y)|&\le C\int_{I_1}(e^0+|W_2^0|)(\xi,y)\,\mathrm d\xi.
 \end{aligned}
\]
Cauchy--Schwarz first bounds $\|W_2\|_2$ and then $\|W_1\|_2$ by $C\|e\|_2$. Step~3 uses only the
uniform nonvanishing of $\Pi(\partial_1,\partial_2)$ and bounded first derivatives of the test fields. It
applies on $\omega$ without change.

\emph{Thickness estimate.} The smooth embedding $r$ on $J^2$ gives the uniform patch bounds
in Lemma~\ref{lemma:3.1}. Slicing and averaging are intrinsic, and the optimality test has compact
support in the chart \eqref{eq:D.6}. Thus \eqref{eq:1.8} holds with the same sharp exponent.

\emph{Directional traces and approximation.} For $\beta>8/3$, test the zero-extended version of \eqref{eq:2.4}
for the averaged displacements against arbitrary $\zeta\in C_c^\infty(\mathbb R^2)$. By \eqref{eq:4.5} and $\|M_h\|_1\to0$,
the argument of Section~\ref{sec:4} gives
\[
 \partial_{x_i}w_i^0=\left(\Upsilon(\eta)_{ii}+\sum_k\Gamma^k_{ii}w_k\right)^0
 \in L^2(\mathbb R^2),\qquad w_i=\langle W,\partial_i\rangle\circ\alpha,
\]
where the coefficients and strains are written in the chart. Thus the limiting traces are
precisely those required in \eqref{eq:D.8}.

For recovery, $C_c^\infty(\omega)$ is dense in $H_{i,0}(\omega)$ for the norm
$\|f^0\|_2+\|\partial_{x_i}f^0\|_2$. Localize $f^0$ by
a smooth partition of unity on interior sets and Lipschitz boundary charts. By the product
rule each piece and its $i$th derivative are in $L^2$. Translate each boundary piece by $\epsilon$ in the
inward direction of its graph chart. Since the supports are compactly contained in the
charts, the translated supports lie in $\omega$ at distance at least $c\epsilon$ from the boundary. Mollify
at radius $o(\epsilon)$. Both operations commute with $\partial_{x_i}$ and converge to the identity in $L^2$ on the
fields and their derivatives.

Use these approximants in Section~\ref{sec:5} and recover the mixed component by division by
$\Pi(\partial_1,\partial_2)$. Appendix~\ref{sec:A} uses interior convolution and a frame regular up to the boundary.
The oscillations have compact support, and the critical equality proof uses the same
physical patches and zero traces. This completes the extension.
\end{proof}

\pdfbookmark[1]{Declarations}{declarations}
\section*{Declarations}
\noindent\textbf{Ethical approval.} This article contains no studies involving human participants or animals conducted by the authors.

\noindent\textbf{Competing interests.} The authors declare that they have no known competing interests.

\begingroup
\small
\pdfbookmark[1]{References}{references}

\endgroup

\medskip\noindent
{\small\textsc{Liang-Biao Chen}\\
Hetao Institute of Mathematics and Interdisciplinary Sciences (HIMIS), Shenzhen, Guangdong, 518045, China;\\
School of Mathematics and Statistics, Key Laboratory of Complex Systems and Data Science of Ministry of Education, Shanxi University, Taiyuan 030006, China\par}
\medskip\noindent
{\small\textsc{Peng-Fei Yao}\\
School of Mathematics and Statistics, Key Laboratory of Complex Systems and Data Science of Ministry of Education, Shanxi University, Taiyuan 030006, China;\\
Key Laboratory of Systems and Control Institute of Systems Science, Academy of Mathematics and Systems Science, Chinese Academy of Sciences, Beijing 100190, P. R. China\\
\emph{Email.} \href{mailto:pfyao@iss.ac.cn}{pfyao@iss.ac.cn}\par}
\end{document}